\documentclass[final,12pt]{article}
\usepackage[english]{babel}

\usepackage{amsmath,amssymb,amsfonts,amsthm,amscd}
\usepackage{bm}
\usepackage{accents}
\usepackage{soul}
\usepackage[mathscr]{euscript}
\usepackage{booktabs}
\usepackage{multirow}
\usepackage{graphicx}
\usepackage{tikz}
\usepackage{xcolor,colortbl}
\usepackage{subcaption}
\usepackage{float}
\usepackage{ctable}
\usepackage{upgreek}
\usepackage{epstopdf}
\usepackage{booktabs}
\usepackage{multirow}
\usepackage{algorithm}
\usepackage{algpseudocode}

\usepackage{makeidx}
\usepackage{enumerate}
\usepackage{cite}
\usepackage{aliascnt}
\usepackage{nameref}
\usepackage{lipsum}
\usepackage{psfrag}

\usepackage{hyperref}

\newcommand{\N}{\ensuremath{\mathbb{N}}}
\newcommand{\G}{\ensuremath{\mathbb{G}}}

\newcommand{\R}{\ensuremath{\mathbb{R}}}
\newcommand{\C}{\ensuremath{\mathbb{C}}}

\renewcommand{\a}{\mathbf{a}}
\renewcommand{\b}{\mathbf{b}}

\newcommand{\p}{\mathbf{p}}
\newcommand{\q}{\mathbf{q}}

\renewcommand{\Re}{\mathrm{Re}\,}
\renewcommand{\Im}{\mathrm{Im}\,}

\renewcommand{\u}{\mathbf{u}}

\usepackage{mathtools}

\newcommand{\x}{\mathbf{x}}
\newcommand{\y}{\mathbf{y}}

\newcommand{\z}{\mathbf{z}}

\renewcommand{\u}{\mathbf{u}}

\newcommand{\bw}{\mathbf{w}}

\newtheorem{defi}{Definition}
\newtheorem{lemma}[defi]{Lemma}
\newtheorem{theorem}[defi]{Theorem}

\newtheorem{remark}[defi]{Remark}

\begin{document}
\title{Localization and Coupled Polarization Recovery of Radiating Elastic Point Sources}
\author{Thu Le\thanks{Department of Mathematics, University of Wisconsin-Madison, Madison, WI 53706; (\texttt{tle38@wisc.edu})} \and Dinh-Liem Nguyen\thanks{Department of Mathematics, Kansas State University, Manhattan, KS 66506; (\texttt{dlnguyen@ksu.edu})}   
}
\date{}
\maketitle
\begin{abstract}
We develop a direct method for reconstructing multiple radiating point sources for the two-dimensional time-harmonic elastic wave equation from boundary measurements at a single frequency. The method extends our earlier reconstruction framework for electromagnetic
sources (Harris et al., 2025, \textit{Inverse Problems}, \textbf{41}, 015003), while  introducing a new approach for recovering the source polarization vectors. By accounting for interactions among the sources, especially when they are not well separated, this new approach achieves 
improved accuracy. 
We first derive an integral representation that expresses a boundary-data functional in terms of the imaginary part of the elastic Green tensor, and then construct imaging functions for determining the number and locations of the sources. Their localization properties are analyzed by exploiting the compressional and shear components of the Green tensor. Once the source locations are identified, their polarization vectors are recovered simultaneously through a linear system that captures source interactions. A sequential procedure further enables the reconstruction of sources with notably different strengths. Numerical experiments demonstrate the accuracy and robustness of the method.

\vspace{1em}
\end{abstract}
 
\section{Introduction}
Inverse source problems for wave equations arise in a variety of applications in imaging, sensing, and nondestructive testing \cite{Leone2018, Badia2002}. A fundamental objective is to determine unknown radiating sources from measurements of the wave field away from their support. A major challenge for time-harmonic inverse source problems is the possible presence of non-radiating sources, which may lead to nonuniqueness at a fixed frequency \cite{Monk2006,  Hauer2005, bleistein1977nonuniqueness, Dassios2005}. One important approach to addressing this issue is to employ measurements over multiple frequencies. Significant results on uniqueness, increasing stability, and numerical reconstruction with multifrequency data have been obtained for acoustic, elastic, and electromagnetic inverse source problems; see, for example, \cite{BAO202012, Bao2010, Isakov_2007, Valdivia_2009,  Wang2019, Peijun2017, Loc2019, acosta2012multifrequency, nguyen2023reconstructing, Isakov2021, Valdivia2012, Wang2018, ChengIsakovLu2016, Wang2019F, GriesmaierSchmiedecke2017}. 
In this work, we focus instead on a class of point sources for which uniqueness holds given boundary measurements at a single fixed frequency, and we seek to simultaneously determine the number of sources, their locations, and their polarization vectors.

Direct sampling and integral-based methods  have recently provided efficient alternatives to iterative optimization approaches for inverse source problems (see, e.g., \cite{Nguyen_2024, Nguyen_2023, Inui2005, Abdelaziz2017, zhang2019, WANG2022, CMAMP404311}). These methods construct explicitly computable imaging functions from the measured data and exploit their local behavior to identify the unknown sources. Their main advantages are simplicity, low computational cost, and robustness with respect to measurement noise.

 Several sampling methods have been developed for the reconstruction of elastic sources. The paper~\cite{WANG2022} proposed a multifrequency direct imaging method for recovering the locations and moment tensors of elastic point sources from boundary Cauchy data. More recently, the authors in~\cite{CMAMP404311} developed a direct sampling method for reconstructing elastic point forces from compressional and shear far-field patterns, while \cite{Liu2025} investigated the quantitative reconstruction of distributed elastic and electromagnetic sources using multifrequency far-field data. These methods exploit appropriately chosen frequencies to match the compressional and shear wavenumbers. In contrast, the present work uses boundary Cauchy data at a single fixed frequency without requiring the separation of the measured wave field into its compressional and shear components. Furthermore, rather than neglecting interactions among point sources in the recovery of their polarization vectors, we explicitly incorporate these interactions into a coupled linear system, whose unique solvability is established without a large-separation assumption.

In our earlier work \cite{Nguyen_2024}, we developed a direct reconstruction method for radiating sources in Maxwell's equations from single-frequency Cauchy data, recovering the locations and polarization vectors of multiple electromagnetic sources. The recovery of the polarizations there, however, requires the sources to be separated by distances large compared with the wavelength, so that interactions between distinct source locations may be neglected.

This far-separation approximation is considerably more restrictive in two-dimensional elasticity. The relevant interaction terms decay only as $\mathcal{O}(\mathrm{dist}^{-1/2})$, in contrast to the $\mathcal{O}(\mathrm{dist}^{-1})$ decay in the three-dimensional electromagnetic setting, where $\mathrm{dist}$ denotes the distance
between sources. Thus, interactions between distinct sources can remain significant at moderate separations. Accordingly, a main contribution of this work is a new approach to polarization recovery that retains these interactions rather than neglecting them. Once the source locations are identified, their polarization vectors are recovered simultaneously from a finite-dimensional linear system whose coefficient matrix is assembled from the values $\operatorname{Im}\G(\x_i,\x_j)$ at pairs of reconstructed source locations $\x_i$ and $\x_j$, where $\G$
is the elastic Green tensor. We prove that this matrix is symmetric positive definite for arbitrary distinct source locations. Consequently, the polarization recovery system is uniquely solvable  
without the far-separation approximation required by the previous electromagnetic approach.

Following the general framework of~\cite{Nguyen_2024}, we derive a boundary integral identity and use it to construct imaging functions for locating the elastic point sources. The presence of compressional and shear waves with distinct wavenumbers requires a corresponding analysis of the elastic Green tensor to establish the localization properties of these functions. As in the electromagnetic setting, a sequential procedure is used to reconstruct sources with significantly different polarization magnitudes by successively identifying dominant sources and removing their contributions. Combined with the new simultaneous polarization recovery described above, this yields an efficient reconstruction method applicable to both real- and complex-valued polarization vectors. Numerical experiments demonstrate accurate reconstruction of multiple sources, including closely spaced sources and sources of significantly different strengths, in the presence of measurement noise.

The remainder of the paper is organized as follows. Section \ref{se:setup} formulates the  inverse source problem. Section \ref{sec:method} derives the integral representation, introduces and analyzes the imaging functions, develops the polarization recovery and sequential reconstruction procedures, and  establishes stability estimates. Section \ref{sec:numerics} presents numerical experiments, and Section \ref{se:conclusions} concludes the paper.

\section{Problem formulation} 
\label{se:setup}
Let $\Omega\subset \R^2$ be a bounded open domain with a sufficiently smooth boundary $\partial \Omega$ (for example, of class $C^2$). Assume that the exterior $\R^2\setminus \overline{\Omega}$ is connected.  
We consider a finite number $N\in \N$ of point sources located at $\x_j\in \Omega $, each with an associated nonzero polarization vector  $\p_j\in \C^2$, for $j=1,2,\dots, N$. 
Suppose that the sources are distinct from one another, with $\min_{i\neq j} |\x_i-\x_j| \geq \varepsilon$ for some $\varepsilon>0$. 
In a homogeneous isotropic medium, these sources generate a time-harmonic elastic wave described by the displacement field $\u$, which satisfies the following Navier equation:
\begin{align}
    \mu \Delta \u +(\lambda+\mu) \nabla \nabla\cdot \u + \omega^2 \u = -\sum _{j=1}^N\p_j\delta_{\x_j} \quad \text{ in } \mathbb{R}^2,\label{eq:navier}
\end{align}
where $\delta_{\x_j}$ is the Dirac delta distribution centered at $\x_j$, and $\omega>0$ is a fixed angular frequency,  with Lamé constants $\lambda$ and $\mu$  independent of $\omega$, satisfying $\mu>0$ and $\lambda+\mu>0.$ 
We denote by 
$$k_p=\frac{\omega}{\sqrt{\lambda+2\mu}},\qquad k_s=\frac{\omega}{\sqrt{\mu}},$$ the compressional and shear wavenumbers, respectively.  

It is well-known that the displacement field admits the Helmholtz decomposition $\u=\u_p+\u_s$ in $\mathbb{R}^2\setminus\overline{\Omega}$,
with
\begin{align*}
    \u_p = -\frac{1}{k_p^2} \nabla \nabla \cdot \u , \qquad 
    \u_s = -\frac{1}{k_s^2} \nabla^\bot \nabla^\bot \cdot \u,
\end{align*}
where $\nabla^\bot:=(-\partial_2,\partial_1)^\top$.
To complete the definition of the problem, we impose the  Kupradze-Sommerfeld radiation condition on the compressional and shear components:
\begin{align}
    \lim_{r\rightarrow\infty }\sqrt{r}(\partial_r\u_p-ik_p\u_p)=0,\qquad \lim_{r\rightarrow\infty }\sqrt{r}(\partial_r\u_s-ik_s\u_s)=0,\qquad r=|\x|, \label{eq:rad}
\end{align}
which hold uniformly with respect to $\x/ |\x|$.

The forward problem \eqref{eq:navier}--\eqref{eq:rad} is known to admit a unique radiating solution (see, e.g., \cite{Kupradze1979, Bao2017}). In addition, the fundamental solution to \eqref{eq:navier}--\eqref{eq:rad} is given by the following second-order elastic Green tensor:
\begin{align}
    \G(\x,\y)=\frac{ik^2_s}{4\omega^2}H_0^{(1)}(k_s|\x-\y|)I_2+\frac{i}{4\omega^2}\nabla_\x\nabla_\x^\top (H_0^{(1)}(k_s|\x-\y|)-H_0^{(1)}(k_p|\x-\y|)),
    \label{eq:Greentensor}
\end{align}
for any $\mathbf{x} \ne \mathbf{y}$, where $H_0^{(1)}$  is the Hankel function of the first kind and order zero, while  $I_2$ is the 2-by-2 identity matrix. As a result, the radiating solution to \eqref{eq:navier}--\eqref{eq:rad} can be expressed as
\begin{align}
    \u(\x)=\sum_{j=1}^N \G(\x,\x_j)\p_j, \qquad \x\in\mathbb R^2\setminus\{\x_1,\dots,\x_N\}. \label{eq:u_sum_in_G}
\end{align}

We conclude this section by stating the   inverse source problem
of interest.
\\~\\
\textbf{Inverse problem.} Given the boundary measurements of $\u$,  
   $ \nabla\times\u$ and $
    \nabla\cdot\u$ on $\partial\Omega$ at a fixed frequency $\omega>0$,
determine the number of unknown sources $N$, along with their locations $\x_j$, and polarization vectors $\p_j$, for $j=1,2,\ldots,N$.

For the class of point sources considered in this work, uniqueness of the inverse source problem at a single fixed frequency follows from Rellich's lemma and unique continuation. Indeed, if two configurations of point sources generate identical boundary data, the difference of their radiating fields vanishes outside the measurement domain and, by analyticity, everywhere away from the source locations. Applying the Navier operator in the distributional sense then yields equality of the two source distributions. A similar argument is used in the proof of Theorem 6.

\section{A fast integral-based method for elastic sources} 
\label{sec:method}
In this section, we develop a fast integral-based method for solving the elastic inverse source problem.
We first introduce a new base function and derive its properties in Section \ref{se:base}. 
We then define imaging functions  in Section~\ref{sec: real} for elastic source reconstruction and provide a theoretical analysis of their resolution. 
In Section~\ref{se:algorithm}, we derive a linear system for recovering
the source polarization vectors, study its unique solvability, and present
the reconstruction algorithm.
Finally, Section~\ref{se:stability}
analyzes the stability of the method with respect to measurement noise.

\subsection{The base function}
\label{se:base}
We now introduce a function that will serve as a base for  our reconstruction method. 
For a given nonzero vector $\mathbf{q} \in \mathbb{R}^2$ and a sampling point $\mathbf{z} \in \mathbb{R}^2$, we define the elastic base function as
\begin{align}
         I(\z,\q):=\int_{\partial \Omega} & \hspace{0.2cm}\mu\left[ \u \times (\nabla \times
        \Im \G(\x,\z)\q)  - \Im \G(\x,\z)\q 
 \times (\nabla \times \u)\right] \cdot \nu\notag\\
     &+ (2\mu+\lambda)\left[(\u\cdot \nu) (\nabla \cdot  \Im \G(\x,\z)\q) - (\Im \G(\x,\z)\q \cdot \nu)(\nabla \cdot \u)\right] ds(\x),
    \label{eq:base}
\end{align}
where $\nu$ is the outward unit normal to $\partial\Omega$ and we use
the smooth extension of $\Im\G$ at $\x=\z$. Throughout, we use the bilinear dot product for complex-valued vectors  $\a\cdot\b:=\a^\top\b$, and the  conventions
$\nabla\times\a:=\partial_1a_2-\partial_2a_1$ and
$\a\times c:=(a_2c,-a_1c)^\top$ for $\a=(a_1,a_2)^\top$ and a scalar $c$.

Note that the base function \eqref{eq:base} can be computed directly using the boundary data and the imaginary part of the elastic Green tensor.  Its implementation is cheap and fast, as discussed further in Section~\ref{sec:numerics}. Furthermore, it provides a useful representation  for the analysis of our numerical method, as shown in the following lemma.

\begin{lemma} 
\label{lemma:sum}
For any sampling point $\z\in \R^2$, the base function  $I(\z,\q)$ defined in \eqref{eq:base} satisfies 
  \begin{align}
I(\z,\q) = \sum_{j=1}^N\p_j \cdot \Im \G(\x_j,\z)\q.\label{Iequalsumsource}
\end{align}
\end{lemma}
\begin{proof}
We first verify that, for any $\p\in\mathbb C^2$, $\q\in\mathbb R^2$, $\z\in\mathbb R^2$, and $\y\in\Omega$, the following identity holds:
\begin{align}
&\int_{\partial \Omega}  \hspace{0.2cm}\mu\left[ \G(\x,\y)\p \times (\nabla \times
        \Im \G(\x,\z)\q)  - \Im \G(\x,\z)\q 
 \times (\nabla \times \G(\x,\y)\p)\right] \cdot \nu\notag\\
     & \hspace{1.2cm} + (2\mu+\lambda)\left[(\G(\x,\y)\p\cdot \nu) (\nabla \cdot  \Im \G(\x,\z)\q) - (\Im \G(\x,\z)\q \cdot \nu)(\nabla \cdot \G(\x,\y)\p)\right] ds(\x) \notag \\[0.3em]
     & = \p \cdot \Im \G(\y,\z)\q. \label{eq:Greenid}
\end{align}
For convenience, we set $
\a(\x):=\G(\x,\y)\p$ and
$\b(\x):=\Im\G(\x,\z)\q
$.
Choose $0<\epsilon<\operatorname{dist}(\mathbf y,\partial\Omega)$
and set $\Omega_\epsilon
:=\Omega\setminus\overline{B_\epsilon(\mathbf y)}$,
  where $ B_\epsilon(\y)\subset \R^2$ is the disk of radius $\epsilon >0$ centered at $\y$. Let $\nu_\epsilon$ be the outward unit normal to $\partial \Omega_\epsilon$. Then $\nu_{\epsilon} =\nu $ on $\partial \Omega$ and $\nu_{\epsilon} =-\nu_B $ on $\partial B_\epsilon$, where $\nu_B$ is the outward unit normal to the disk. Since $\a$ and $\b$ are smooth in $\Omega_\epsilon$, we apply the identity
$
\a\cdot \Delta \b-\Delta \a\cdot \b
=
\nabla\cdot(
\a \times (\nabla \times \b)-\b \times (\nabla \times \a)
+\a\,\nabla\cdot \b-\b\,\nabla\cdot \a
)
$
in $\Omega_\epsilon$. Then, by the Divergence Theorem,
\begin{align}
&\int_{\partial \Omega_\epsilon} [\a \times (\nabla \times \b) - \b \times (\nabla \times \a)] \cdot \nu_{\epsilon}
+ (\a \cdot \nu_{\epsilon}) \nabla \cdot \b - (\b \cdot \nu_{\epsilon}) \nabla \cdot \a \,ds \notag \\
& =
\int_{\Omega_\epsilon} \a \cdot \Delta \b - \b \cdot \Delta \a \, d\x.
\label{eq:div1}
\end{align}
We can also obtain
\begin{align}
\int_{\partial \Omega_\epsilon} (\a \cdot \nu_{\epsilon}) \nabla \cdot \b - (\b \cdot \nu_{\epsilon}) \nabla \cdot \a \, ds 
=
\int_{\Omega_\epsilon} \a \cdot \nabla (\nabla \cdot \b) - \b \cdot \nabla(\nabla\cdot \a) \, d\x.
\label{eq:div2}
\end{align}
Multiplying \eqref{eq:div1} by $\mu$ and \eqref{eq:div2} by $\lambda+\mu$, then adding the two expressions and using that both $\a$ and $\b$ satisfy the homogeneous form of the Navier equation \eqref{eq:navier} in $\Omega_\epsilon$,
we derive
\begin{align}
   &  \int_{\partial \Omega _\epsilon} \mu[\a \times (\nabla \times \b) - \b \times (\nabla \times \a)] \cdot \nu_{\epsilon}
    + (2\mu +\lambda)[(\a \cdot \nu_{\epsilon}) \nabla \cdot \b - (\b \cdot \nu_{\epsilon}) \nabla \cdot \a] \,ds 
    =0.
    \label{eq:rhs0}
\end{align}
In addition, using the asymptotic properties of the Green's tensor, we can show that 
\begin{align*}
    &\lim_{\epsilon \rightarrow 0} \int_{ \partial B_\epsilon} \a \times (\nabla \times \b) \cdot \nu_{B} \,ds=0, \quad  \lim_{\epsilon \rightarrow 0} \int_{ \partial B_\epsilon} \b \times (\nabla \times \a) \cdot \nu_{B} \,ds=\frac{-1}{2\mu}\p \cdot \b(\y),\\
     &\lim_{\epsilon \rightarrow 0} \int_{ \partial B_\epsilon} (\a \cdot \nu_B) \nabla \cdot \b\,ds=0, \quad \lim_{\epsilon \rightarrow 0} \int_{ \partial B_\epsilon}  (\b \cdot \nu_{B}) \nabla \cdot \a \,ds=\frac{-1}{2(2\mu +\lambda)}\p \cdot \b(\y).
\end{align*}
Therefore, letting $\epsilon \to 0$ in \eqref{eq:rhs0} and using $\nu_{\epsilon} =-\nu_B$ on $\partial B_\epsilon$, we arrive at
\begin{align*}
      &  \int_{\partial \Omega} \mu[\a \times (\nabla \times \b) - \b \times (\nabla \times \a)] \cdot \nu
    + (2\mu +\lambda)[(\a \cdot \nu) \nabla \cdot \b - (\b \cdot \nu) \nabla \cdot \a] \,ds 
    = \p \cdot \Im \G(\y,\z)\q,
\end{align*}
which proves \eqref{eq:Greenid}. 

Finally, substituting the representation \eqref{eq:u_sum_in_G} of $\u$ into the definition of $I(\z,\q)$ in \eqref{eq:base}, and then applying \eqref{eq:Greenid} with $\y=\x_j$ and $\p=\p_j$ for each $j=1,2,\dots,N$, yields
\begin{align*}
 I(\z,\q)  &=  \sum_{j=1}^N\int_{\partial \Omega}  \hspace{0.2cm}\mu\left[ \G(\x,\x_j)\p_j \times (\nabla \times
        \Im \G(\x,\z)\q)  - \Im \G(\x,\z)\q 
 \times (\nabla \times \G(\x,\x_j)\p_j)\right] \cdot \nu\notag\\
     & \hspace{1.2cm} + (2\mu+\lambda)\left[(\G(\x,\x_j)\p_j\cdot \nu) (\nabla \cdot  \Im \G(\x,\z)\q) - (\Im \G(\x,\z)\q \cdot \nu)(\nabla \cdot \G(\x,\x_j)\p_j)\right] ds(\x) \notag \\
         &=\sum_{j=1}^N\p_j \cdot \Im \G(\x_j,\z)\q. \qedhere
\end{align*}
\end{proof}
\begin{remark}
\label{re:decayI}
Let $\mathbf{X}:=\{\x_1,\ldots,\x_N\}$ denote the set of source locations.
For fixed $\q$, the decay of the elastic Green tensor gives
$\bigl|\p_j\cdot\Im\G(\x_j,\z)\q\bigr|
=\mathcal{O}\bigl(|\z-\x_j|^{-1/2}\bigr)$ as $|\z-\x_j|\to\infty$.
This estimate, together with the triangle inequality applied to the
finite sum in Lemma~\ref{lemma:sum}, implies that the base function
decays as the sampling point $\z$ moves away from the sources.
Specifically,
$$
    |I(\z,\q)|
    =\mathcal{O}\bigl(\operatorname{dist}(\z,\mathbf{X})^{-1/2}\bigr),
    \qquad \text{as } \operatorname{dist}(\z,\mathbf{X})\to\infty.
$$
\end{remark}

\subsection{Imaging functions}
\label{sec: real}
We next introduce the imaging functions for reconstructing elastic sources.
To illustrate the main ideas, we first consider the simple case of sources with real-valued polarization vectors of comparable magnitudes. The analysis is then extended to more general settings in Section \ref{se:algorithm}, including sources with possibly complex-valued polarization vectors of varying magnitudes.

From the  base function defined in \eqref{eq:base}, for a fixed $s\ge 1$,  we construct an imaging function as
\begin{align}
    \widetilde{I_s}(\z) 
    := |I(\z,\mathbf{e}_1)|^s + |I(\z,\mathbf{e}_2)|^s,
    \label{eq:I_realp}
\end{align}
where  $\mathbf{e}_1:=(1,0)^\top$ and $\mathbf{e}_2:=(0,1)^\top$. 

The exponent $s$  plays an important role in the resolution of the imaging function, as discussed later in Theorem~\ref{globaldominates}. 
The imaging function is designed to attain significant peaks near the true source locations and to remain small away from the sources.
To justify this behavior, we apply the representation formula in Lemma~\ref{lemma:sum}, which reduces the study  of $\widetilde{I_s}(\z)$ to the analysis of the quantities
$\p\cdot \Im\G(\x,\z)\mathbf e_i$, for $i=1,2$.

For sampling points away from the sources, the decay behavior of the base function mentioned in Remark~\ref{re:decayI} implies that the imaging function also decays quickly as the sampling point $\z$ moves away from the sources:
$$
    \widetilde{I_s}(\z) 
    =
    \mathcal{O}\left(\operatorname{dist}(\z,\mathbf{X})^{-s/2}\right), \qquad \text{as }
    \operatorname{dist}(\z,\mathbf{X})\to\infty .
$$

We now analyze the behavior of the imaging function near a source location. 
By Lemma~\ref{lemma:maxim} below, for any nonzero vector $\p\in\mathbb{R}^2$, at least one of the two quantities
$
    |\p\cdot \Im\G(\x,\z)\mathbf e_i|^s, 
    \, i=1,2,
$
attains a maximum at $\z=\x$ in a small neighborhood of the source location $\x$. 
If both quantities attain local maxima at $\z=\x$, then their sum also attains a maximum at the source location. 
When the polarization magnitudes are comparable, the imaging function is then expected to peak at source locations.
If only one quantity attains a local maximum at $\z=\x$, a more careful treatment is needed; this case is addressed in Theorem~\ref{globaldominates}.

 \begin{lemma}
 \label{lemma:maxim}
      Let  $\x\in \R^2$, and $\p=(p_1,p_2)^\top\in \R^2$ be nonzero. Then, for any    $s\ge 1$, at least one of the two functions $|\p \cdot \Im \G(\x,\z){\bf{e}}_1|^s$, $|\p \cdot \Im \G(\x,\z){\bf{e}}_2|^s$ attains its maximum at $\z=\x$ in a small neighborhood of $\x$.
 \end{lemma}
 \begin{proof}
    Let us define the constant $C=C(k_s,k_p)$ as 
    \begin{align}
    \label{constC}
        C:=\frac{(3k_s^4+k_p^4)(k_s^4+3k_p^4)}{(k_s^4-k_p^4)^2}.
    \end{align}
Since the wavenumbers satisfy \(k_s>k_p>0\), we also have
$
(3k_s^4+k_p^4)(k_s^4+3k_p^4) > 3(k_s^4-k_p^4)^2.
$
Hence, \(C>3\). This guarantees that the components of the nonzero vector $\p=(p_1,p_2)^\top$ must satisfy at least one of the following conditions:
\begin{align}
\label{condi}
 p_2^2 < C p_1^2,
\text{ or }\quad  p_1^2 < C p_2^2.
\end{align} 
Without loss of generality, assume that $ p_2^2 < C p_1^2$. Since $\p \ne 0$, this condition implies that $p_1 \ne 0$.  Next, letting $\mathbf{w}=\mathbf{x}-\mathbf{z}$, we consider
\begin{align}
     \p \cdot\Im\G(\x,\z) {\bf{e}}_1 &=  \frac{k^2_s}{4\omega^2}J_0(k_s|\mathbf{w}|)p_1  
       - \frac{1}{4\omega^2}(k_s^2J_0(k_s|\mathbf{w}|) - k_p^2J_0(k_p|\mathbf{w}|))\frac{w_1^2p_1+w_1w_2p_2}{|\mathbf{w}|^2} \notag \\
     & + \frac{1}{4\omega^2}(k_sJ_1(k_s|\mathbf{w}|)-k_pJ_1(k_p|\mathbf{w}|))\left(2\frac{w_1^2p_1+w_1w_2p_2}{|\mathbf{w}|^2}-p_1\right)\frac{1}{|\mathbf{w}|}.
     \label{eq:pImGe1}
\end{align}
Recall the Taylor expansions for the Bessel functions around the origin
$
J_0(x) = 1-\frac{x^2}{4} + \mathcal{O}(x^4)$ and 
$J_1(x) = \frac{x}{2}-\frac{x^3}{16} + \mathcal{O}(x^5)$. 
Substituting these expansions into \eqref{eq:pImGe1},  we then get 
\begin{align}
     \p \cdot\Im\G(\x,\z) {\bf{e}}_1 &=  \frac{k_s^2+k_p^2}{8\omega^2}p_1 \notag
     \\&- \frac{1}{64\omega^2}p_1\left((3k_s^4+k_p^4)|\mathbf{w}|^2-2(k_s^4-k_p^4)\left(w_1^2+w_1w_2\frac{p_2}{p_1}\right)\right)+\mathcal{O}(|\bw|^4), 
     \label{eq:e1taylor}
\end{align}
around $\bw=0$. In addition, the quadratic form satisfies
\begin{align}
   & (3k_s^4+k_p^4)|\mathbf{w}|^2-2(k_s^4-k_p^4)\left(w_1^2+w_1w_2\frac{p_2}{p_1}\right) \notag\\
    & = \left(w_1\sqrt{k_s^4+3k_p^4} -w_2\frac{p_2{(k_s^4-k_p^4)}}{p_1\sqrt{k_s^4+3k_p^4}} \right)^2 + w_2^2\frac{(k_s^4-k_p^4)^2}{(k_s^4+3k_p^4)p_1^2}\left(Cp_1^2 - {p_2^2} \right)\geq c|\mathbf{w}|^2,
    \label{eq:quad}
\end{align}
for some $c>0$,  since the condition $p_2^2<Cp_1^2$ makes the quadratic
form positive definite. Thus, when $|\mathbf{w}|$ is small enough, we derive 
\begin{align*}
    &0 \leq \p \cdot \Im\G(\x,\z){\bf{e}}_1 \leq \frac{k_s^2+k_p^2}{8\omega^2}p_1 , \quad \text{ if } p_1> 0,\\
    &0 \geq \p \cdot \Im\G(\x,\z){\bf{e}}_1 \geq \frac{k_s^2+k_p^2}{8\omega^2}p_1 ,  \quad \text{ if } p_1< 0.
\end{align*}
This leads to $$|\p \cdot \Im\G(\x,\z){\bf{e}}_1| \leq \frac{k_s^2+k_p^2}{8\omega^2}|p_1|,$$ in a small neighborhood of $\x$. Also, because evaluating the function at $\z=\x$ gives 
$$|\p \cdot \Im\G(\x,\x){\bf{e}}_1| = \lim_{|\bw|\rightarrow 0} 
|\p \cdot \Im\G(\x,\z){\bf{e}}_1|=\frac{k_s^2+k_p^2}{8\omega^2}|p_1|,$$
we conclude that the function $|\p \cdot \Im\G(\x,\z){\bf{e}}_1|$ indeed attains its maximum at $\z = \x$ in a small neighborhood of $\x$. 
Consequently, the same result holds for $|\p \cdot \Im\G(\x,\z){\bf{e}}_1|^s$ for any $s\ge 1$.

Similarly, if the condition  $p_1^2 < C p_2^2$ holds, then $|\p \cdot \Im\G(\x,\z){\bf{e}}_2|^s$ is maximal at $\z=\x$ when $\z$ is in a small neighborhood of $\x$.
 \end{proof}

The previous lemma guarantees that at least one of the two quantities
$
    |\p\cdot \Im\G(\x,\z)\mathbf e_i|^s, 
$ for $i=1,2$,
attains a maximum at $\z=\x$ in a small neighborhood of $\x$. 
Moreover, for any nonzero vector $\p\in\mathbb R^2$, at least one of the conditions in \eqref{condi} is satisfied. 
If both conditions hold, then Lemma~\ref{lemma:maxim} ensures that both terms attain a local maximum at $\z=\x$ for any $s\ge 1$, and hence so does their sum.
The next theorem addresses the remaining case where only one condition in \eqref{condi} is satisfied, providing a complete theoretical justification for the behavior of the imaging function.
\begin{theorem}
\label{globaldominates}
     Let  $\x\in \R^2$, $\p=(p_1,p_2)^\top\in \R^2$ be nonzero, and $s\ge 1$. If only one condition  in \eqref{condi}  is satisfied, say $p_2^2 < Cp_1^2$ with $C$ defined in \eqref{constC}, then in a small neighborhood of $\x$, 
     $|\p_{} \cdot \Im \G(\x_{},\z){\bf{e}}_1|^s$  attains its maximum at $\z= \x$, and
     \begin{align}
     \label{ine:dom}
|\p_{} \cdot \Im \G(\x_{},\z){\bf{e}}_2|^s \leq \frac{|\p_{} \cdot \Im \G(\x_{},\x){\bf{e}}_1|^s}{3^{s/2}}.
\end{align}
Consequently, in this neighborhood, the sum 
\begin{align}
    |\p_{} \cdot \Im \G(\x_{},\z){\bf{e}}_1|^s+ |\p_{} \cdot \Im \G(\x_{},\z){\bf{e}}_2|^s
    \label{eq:thesum}
\end{align}
achieves its maximum at $\z=\x$ for all $s\geq s_0$, where  $s_0\geq 1$ is sufficiently large.
\end{theorem}
\begin{proof}
We consider the case where $p_2^2<Cp_1^2$ and $p_1^2\geq Cp_2^2$. Let $\bw=\x-\z$. 
By Lemma~\ref{lemma:maxim},
$|\p\cdot\Im\G(\x,\z)\mathbf e_1|$ attains a local maximum at $\z=\x$, with value
\begin{align}
    |\p\cdot\Im\G(\x,\x)\mathbf e_1|
=\frac{k_s^2+k_p^2}{8\omega^2}|p_1|>0.
\label{eq:pimgxe1}
\end{align}

If $p_2=0$,  the expansion analogous to \eqref{eq:e1taylor} for
$\q=\mathbf e_2$ gives
$|\p\cdot\Im\G(\x,\z)\mathbf e_2|=\mathcal O(|\bw|^2)$ as $|\bw|\to0$.
Hence, for sufficiently small $|\bw|$,
we immediately arrive at the estimate in \eqref{ine:dom}.

If $p_2\ne0$, expanding the second component gives
\begin{align}
\p\cdot\Im\G(\x,\z)\mathbf e_2
&=\frac{k_s^2+k_p^2}{8\omega^2}p_2
-\frac{p_2}{64\omega^2}
\left(w_2\sqrt{k_s^4+3k_p^4}
-w_1\frac{p_1(k_s^4-k_p^4)}
{p_2\sqrt{k_s^4+3k_p^4}}\right)^2 \notag\\
&\quad-\frac{w_1^2}{64\omega^2}
\frac{(k_s^4-k_p^4)^2}{k_s^4+3k_p^4}
\left(Cp_2-\frac{p_1^2}{p_2}\right)
+\mathcal O(|\bw|^4).
\label{eq:e2taylor}
\end{align}
Define
$
f(t):=\frac{k_s^2+k_p^2}{8\omega^2}t
-\frac{w_1^2}{64\omega^2}
\frac{(k_s^4-k_p^4)^2}{k_s^4+3k_p^4}
\left(Ct-\frac{p_1^2}{t}\right)
$ with $t\ne0$. 
For sufficiently small $|\bw|$, the second component has the sign of
$p_2$. Equation~\eqref{eq:e2taylor} then gives, for some $K>0$,
\begin{align*}
0&\leq \p\cdot\Im\G(\x,\z)\mathbf e_2
\leq f(p_2)+K|\bw|^4, \quad\text{if }p_2>0,\\
0&\geq \p\cdot\Im\G(\x,\z)\mathbf e_2
\geq f(p_2)-K|\bw|^4, \quad \text{if }p_2<0.
\end{align*}
Since $p_1^2\geq Cp_2^2$, we have
$0<|p_2|\leq \frac{|p_1|}{\sqrt{C}}$. On the interval joining $p_2$ and
$\frac{\operatorname{sgn}(p_2)|p_1|}{\sqrt C}$, we have $|t|\ge |p_2|>0$. Moreover, for sufficiently small $|\bw|$,
$
f'(t)=\frac{k_s^2+k_p^2}{8\omega^2}
-\frac{w_1^2}{64\omega^2}
\frac{(k_s^4-k_p^4)^2}{k_s^4+3k_p^4}
\left(C+\frac{p_1^2}{t^2}\right)>0.
$
Thus,
\begin{alignat*}{2}
f(p_2) &\leq f\!\left(\frac{|p_1|}{\sqrt{C}}\right) = \frac{k_s^2+k_p^2}{8\omega^2\sqrt{C}}|p_1|, &\qquad&\text{if } 0 < p_2 \leq \frac{|p_1|}{\sqrt{C}}, \\
f(p_2) &\geq f\!\left(-\frac{|p_1|}{\sqrt{C}}\right) = -\frac{k_s^2+k_p^2}{8\omega^2\sqrt{C}}|p_1|, &&\text{if } -\frac{|p_1|}{\sqrt{C}} \leq p_2 < 0.
\end{alignat*}
Combining these bounds and  the identity  \eqref{eq:pimgxe1}, we obtain
$$
|\p\cdot\Im\G(\x,\z)\mathbf e_2|
\leq 
\frac{1}{\sqrt C}|\p\cdot\Im\G(\x,\x)\mathbf e_1|+K|\bw|^4
\leq \frac{1}{\sqrt3}|\p\cdot\Im\G(\x,\x)\mathbf e_1|.
$$
The last inequality holds for sufficiently small $|\bw|$ as $C>3$. Raising both sides to the power $s\ge 1$ gives \eqref{ine:dom}.

We next show that the sum \eqref{eq:thesum} attains a local maximum at $\z=\x$ for sufficiently large $s$.
By \eqref{eq:e1taylor} and \eqref{eq:quad},  there exists a constant $c_1>0$ such that, in a small neighborhood of $\x$,
$$
|\p\cdot\Im\G(\x,\x)\mathbf e_1|
-|\p\cdot\Im\G(\x,\z)\mathbf e_1|
\geq c_1|\bw|^2.
$$
Similarly, for some $c_2>0$,
$$
\big|
|\p\cdot\Im\G(\x,\z)\mathbf e_2|
-|\p\cdot\Im\G(\x,\x)\mathbf e_2|
\big|\leq c_2|\bw|^2,
$$
which follows from \eqref{eq:e2taylor} when $p_2\ne 0$ and from the $\mathcal O(|\bw|^2)$ estimate above when $p_2=0$.
Since $t^s\leq t$ for any $0\leq t\leq 1$ and $s\geq 1$, we have
\begin{align*}
|\p\cdot\Im\G(\x,\x)\mathbf e_1|^s
-|\p\cdot\Im\G(\x,\z)\mathbf e_1|^s
\geq c_1|\p\cdot\Im\G(\x,\x)\mathbf e_1|^{s-1}|\bw|^2.
\end{align*}
By \eqref{ine:dom} and the mean value theorem, we also obtain
\begin{align*}
|\p\cdot\Im\G(\x,\z)\mathbf e_2|^s
-|\p\cdot\Im\G(\x,\x)\mathbf e_2|^s
\leq s c_2\,3^{-(s-1)/2}
|\p\cdot\Im\G(\x,\x)\mathbf e_1|^{s-1}|\bw|^2.
\end{align*}
Combining the two estimates gives, for $\z\neq\x$ sufficiently close to $\x$,
$$
\sum_{i=1}^2 \left(
|\p\cdot\Im\G(\x,\z)\mathbf e_i|^s
-|\p\cdot\Im\G(\x,\x)\mathbf e_i|^s
\right)
\leq
|\p\cdot\Im\G(\x,\x)\mathbf e_1|^{s-1}|\bw|^2
\bigl(s c_2\,3^{-(s-1)/2}-c_1\bigr).
$$
Since $s c_2\,3^{-(s-1)/2}\to 0$ as $s\to\infty$, the right-hand side is strictly negative for all $s\geq s_0$, where $s_0\ge 1$ is sufficiently large. Hence, the sum \eqref{eq:thesum} attains a strict local maximum at $\z=\x$.
\end{proof}

\begin{remark}
\label{re:realpeak}
  We rewrite the imaging function defined in \eqref{eq:I_realp} as
\begin{align*}
    \widetilde{I_s}(\z) = \sum_{i=1}^2 \left|\sum_{j=1}^N\p_j \cdot \Im \G(\x_j,\z){\bf{e}}_i \right|^s.
\end{align*}  
Under the assumption of sufficient source separation, and if all sources have real-valued polarization vectors of comparable magnitudes,  then in a small neighborhood of $\x_j$, for $j=1,2,\ldots,N$,
\begin{align*}
    \widetilde{I_s}(\z) \approx  \left| \p_j \cdot \Im \G(\x_j,\z){\mathbf{e}}_1\right|^s + \left| \p_j \cdot \Im \G(\x_j,\z){\mathbf{e}}_2 \right|^s.
\end{align*}  
By Lemma~\ref{lemma:maxim} and Theorem~\ref{globaldominates},  the
expression on the right   has a maximum at $\z=\x_j$ in this  neighborhood for some $s\ge 1$. Moreover, as noted earlier, $\widetilde{I_s}(\z)$ decays quickly as $\z$ moves away from the sources, with 
$\widetilde{I_s}(\z) 
    =
    \mathcal{O}\left(\operatorname{dist}(\z,\mathbf{X})^{-s/2}\right)$ as $
    \operatorname{dist}(\z,\mathbf{X})\to\infty$. Thus,  $\widetilde{I_s}(\z)$ is expected to have peaks near the source locations $\x_j$ for comparable $|\p_j|$. 
    We use the number and positions of these peaks to estimate $N$ and the source locations.
\end{remark}

Although the preceding analysis relies on sufficient source separation to justify the localization properties of the imaging function, numerical experiments indicate that the function can also resolve sources at moderate separations. We emphasize that this separation assumption concerns the localization stage and is distinct from the far-separation approximation used in polarization recovery in~\cite{Nguyen_2024}. As shown in the next section, the proposed coupled linear system for polarization recovery is uniquely solvable for arbitrary distinct source locations.

For the more general setting of sources with varying magnitudes, together with source polarization recovery, we present the following reconstruction approach in Section \ref{se:algorithm}.  

\subsection{Reconstruction algorithm}
\label{se:algorithm}
We first develop, for clarity, a reconstruction algorithm for sources with real-valued polarization vectors of varying magnitudes, and similar ideas are later extended to the complex-valued case at the end of this section. Assume without loss of generality that $|\p_1| \geq |\p_2| \geq \dots \geq |\p_N|.$
As discussed in Remark \ref{re:realpeak}, the imaging function $ \widetilde{I_s}(\z)$, for some $s\ge 1$, exhibits peaks at the source locations $\x_j$ whose polarization magnitudes dominate those of the remaining sources and are comparable within the group, for $j=1,\hdots,N_1$ where $N_1\in\{1,\dots,N\}$. These peaks allow us to estimate $N_1$ and the source locations $\x_j$. We next recover the corresponding polarization vectors $\{\p_j\}_{j=1}^{N_1}$, where
$
\p^{}_j=(p^{}_{j,1},p^{}_{j,2})^\top.
$
By Lemma \ref{lemma:sum}  
and the fact that the magnitudes $|\p_j|$ dominate those of the remaining polarization vectors, we have
\begin{align} 
I(\x_i,\q) \approx \sum_{j=1}^{N_1} \p_j \cdot \Im \mathbb{G}(\x_j,\x_i)\q, \quad \text{ for } i=1,\dots,N_1. \label{eq: step1_polarI} 
\end{align}
With this, we compute the polarization vectors by taking $\q=\mathbf e_l$ for  $l=1,2$  in \eqref{eq: step1_polarI}.  This yields a linear system of $2N_1$ equations for the $2N_1$ unknown polarization components:
\begin{align}
    A^{(1)}\mathbf p^{(1)}=b^{(1)}.
    \label{eq:step1system}
\end{align}
Here,
$
A^{(1)}\in\mathbb R^{2N_1\times 2N_1},
$
$
\mathbf p^{(1)}\in\mathbb R^{2N_1},
$
and
$
b^{(1)}\in\mathbb R^{2N_1},
$
where

$$
A^{(1)} =
\begin{bmatrix}
A_{1,1} & A_{1,2} & \cdots & A_{1,N_1}\\
A_{2,1} & A_{2,2} & \cdots & A_{2,N_1}\\
\vdots & \vdots & \ddots & \vdots\\
A_{N_1, 1} & A_{N_1, 2} & \cdots & A_{N_1, N_1}
\end{bmatrix},
\qquad
\mathbf p^{(1)} =
\begin{bmatrix}
p_{1,1}\\
p_{1,2}\\
p_{2,1}\\
p_{2,2}\\
\vdots\\
p_{N_1,1}\\
p_{N_1,2}
\end{bmatrix},
\qquad
b^{(1)} =
\begin{bmatrix}
I(\x_1,\mathbf{e}_1)\\
I(\x_1,\mathbf{e}_2)\\
I(\x_2,\mathbf{e}_1)\\
I(\x_2,\mathbf{e}_2)\\
\vdots\\
I(\x_{N_1},\mathbf{e}_1)\\
I(\x_{N_1},\mathbf{e}_2)
\end{bmatrix}.
$$
The matrix $A^{(1)}$ has the block form
where each block $A_{ij}\in\mathbb{R}^{2\times2}$ is given by
$$
A_{ij}
=
\Im \G(\x_j,\x_i)^\top,  \quad \text{ for } i,j=1,\dots,N_1. 
$$
By Theorem~\ref{thm:Aspd},  $A^{(1)}$ is symmetric positive definite, which implies the system \eqref{eq:step1system}
admits a unique solution.
To construct $A^{(1)}$ and $b^{(1)}$, we use the computed locations $\x_j$ and the definition of $I(\z,\q)$ in \eqref{eq:base} given the boundary data. 
The system retains the relevant interaction terms
$\Im \G(\x_j,\x_i)$  rather than neglecting them, improving polarization recovery in two-dimensional elasticity; see Table~\ref{tab:2pt_comp} for an example.

Next, we remove the  contributions of the dominant sources identified in the previous step  and update the base function: 
\begin{align*}
&I_1(\z,\q):=
I(\z,\q)-\sum_{j=1}^{N_1}\p_j \cdot \Im \G(\x_j,\z)\q  =  \sum_{j=N_1+1}^{N}\p_j \cdot \Im \G(\x_j,\z)\q.
\end{align*}
With the computed source parameters, $I_1$ approximates the remaining source contributions.  We then update the imaging function as
$$\widetilde{I}_{s,1}(\z) : = \left|  I_1(\z,\mathbf{e}_1) \right|^s  +\left|  I_1(\z,\mathbf{e}_2) \right|^s.$$
The updated imaging function retains a structure similar to that of  $\widetilde{I}_{s}(\z)$ and hence exhibits similar behavior. If $N_1 < N$, suppose that 
 among the remaining sources, those at $\x_j$ for $j=N_1+1,\ldots, N_2$ have polarization magnitudes that dominate all the others and are comparable to each other.
We use the significant peaks of $\widetilde{I}_{s,1}(\z)$ to identify $N_2\in \{N_1+1,\dots,N\}$ and locate this next group of sources.
We then compute the corresponding polarization vectors $\{\p_j\}_{j=N_1+1}^{N_2}$, where $\p_j=(p_{j,1}, p_{j,2})^\top$. Again, since  the source strengths $|\p_j|$ dominate those of the remaining sources, we have
$$
I_1(\x_i,\q)
\approx
\sum_{j=N_1+1}^{N_2}
\p_j\cdot \Im \G(\x_j,\x_i)\q, \quad \text{ for } i=N_1+1,\dots,N_2.
$$
Taking $\q=\mathbf{e}_l$ for $l=1,2$ gives $2(N_2-N_1)$ equations for the $2(N_2-N_1)$ unknown polarization components. We therefore recover the polarization vectors of the sources in this group simultaneously by solving the coupled system
$$
A^{(2)}\mathbf{p}^{(2)}=b^{(2)}.
$$
Here,
$$
A^{(2)}
=
\begin{bmatrix}
A_{N_1+1,N_1+1} &   \cdots & A_{N_1+1,N_2}\\
\vdots &\ddots & \vdots\\
A_{N_2, N_1+1}  & \cdots & A_{N_2, N_2}
\end{bmatrix},\qquad 
\mathbf{p}^{(2)}
=
\begin{bmatrix}
p_{N_1+1,1} \\
p_{N_1+1,2} \\
\vdots\\
p_{N_2,1} \\
p_{N_2,2} 
\end{bmatrix}
 ,
\qquad
b^{(2)}
=
\begin{bmatrix}
I_1(\x_{N_1+1},\mathbf{e}_1)\\
I_1(\x_{N_1+1},\mathbf{e}_2)\\
\vdots\\
I_1(\x_{N_2},\mathbf{e}_1)\\
I_1(\x_{N_2},\mathbf{e}_2)
\end{bmatrix}.
$$
Again, each block
$
A_{ij} =  \Im \G(\x_j,\x_i)^\top,
$
for $i,j=N_1+1,\dots,N_2$.

We repeat this process to determine the other sources. We summarize the reconstruction  process  in Algorithm 1 below to recover all elastic sources with real-valued polarization vectors of varying magnitudes.

\begin{algorithm}[H]
\caption{Elastic source reconstruction}
\label{alg:step_reconstruction}
\centering
\scalebox{0.9}{%
\begin{minipage}{1.08\textwidth}
\begin{algorithmic}[1]
    
    \State \textbf{Initialization:} Set $N_0 \gets 0$, $I_0(\mathbf{z}, \mathbf{q}) \gets I(\mathbf{z}, \mathbf{q})$, and $n \gets 1$.
    
    \Statex \textbf{Step 1: }
    \State Identify source locations $\{\mathbf{x}_j\}_{j=1}^{N_1}$ using significant peaks of $\widetilde{I}_{s}(\mathbf{z})$ for $s\ge 1$.
    \State Estimate polarizations $\{\mathbf{p}_j\}_{j=1}^{N_1}$ by solving $A^{(1)}\mathbf{p}^{(1)} = b^{(1)}$,
    \Statex \quad \ {where} $A^{(1)} \in \mathbb{R}^{2N_1 \times 2N_1}$ has blocks $A_{ij} = \Im \mathbb{G}(\mathbf{x}_j, \mathbf{x}_i)^\top$, and $b^{(1)} \in \mathbb{R}^{2N_1}$ has 
    \Statex \quad \ components $b_{2(j-1)+l}^{(1)} = I(\mathbf{x}_j, \mathbf{e}_l)$ for $l=1,2$ and $i,j=1,\dots, N_1$.
     \Statex {\textbf{Step $n$ ($n \ge 2$): }}
    \Loop 
        \State $n \gets n + 1$
        \State Update base function: $I_{n-1}(\mathbf{z}, \mathbf{q}) = I_{n-2}(\mathbf{z}, \mathbf{q}) - \sum_{j=N_{n-2}+1}^{N_{n-1}} \mathbf{p}_j \cdot \Im \mathbb{G}(\mathbf{x}_j, \mathbf{z})\mathbf{q}$.
        \State Update imaging function: $\widetilde{I}_{s,n-1}(\mathbf{z}) = |I_{n-1}(\mathbf{z},\mathbf{e}_1)|^s + |I_{n-1}(\mathbf{z},\mathbf{e}_2)|^s$.
        \If{ $\widetilde{I}_{s,n-1}(\mathbf{z})$ no longer exhibits significant peaks}
            \State \textbf{break} \Comment{Termination criterion met}
        \EndIf
         \State Locate next source group $\{\mathbf{x}_j\}_{j=N_{n-1}+1}^{N_n}$ using significant  peaks of $\widetilde{I}_{s,n-1}(\mathbf{z})$.
        
        \State Estimate polarizations $\{\mathbf{p}_j\}_{j=N_{n-1}+1}^{N_n}$ by solving $A^{(n)}\mathbf{p}^{(n)} = b^{(n)}$,
        \Statex \qquad \ {where} $m_n := N_n - N_{n-1}$, $A^{(n)} \in \mathbb{R}^{2m_n \times 2m_n}$ with $A_{ij} = \Im \mathbb{G}(\mathbf{x}_j, \mathbf{x}_i)^\top$, and 
        \Statex \qquad \ $b^{(n)} \in \mathbb{R}^{2m_n}$ has entries $b_{2(j - N_{n-1} - 1) + l}^{(n)} = I_{n-1}(\mathbf{x}_j, \mathbf{e}_l)$ for $l=1,2$ and $i,j = N_{n-1}+1, \dots, N_n$.
    \EndLoop
    
    \State \Return Total sources $N \gets N_{n-1}$, locations $\{\mathbf{x}_j\}_{j=1}^N$, and polarizations $\{\mathbf{p}_j\}_{j=1}^N$.
\end{algorithmic}
\end{minipage}%
}
\end{algorithm}

The algorithm terminates once the updated imaging function $\widetilde{I}_{s,n-1}(\mathbf{z})$ no longer exhibits significant peaks; in practice, this occurs when $\max_{\mathbf{z}} \widetilde{I}_{s,n-1}(\mathbf{z})$ drops below a prescribed threshold selected relative to the background level. Developing a rigorous stopping criterion is an interesting direction for future work.
The following theorem establishes the well-posedness and characterizes the conditioning of the linear systems used for polarization recovery in Algorithm~\ref{alg:step_reconstruction}.

\begin{theorem}
\label{thm:Aspd}
For an integer $M \ge 1$, let $\{\mathbf{x}_j\}_{j=1}^M \subset \mathbb{R}^2$ be $M$ distinct points. Define the block matrix $A \in \mathbb{R}^{2M \times 2M}$ with $2 \times 2$ blocks given by
$$
A_{ij} = \Im \mathbb{G}(\mathbf{x}_j, \mathbf{x}_i)^\top, \qquad i, j = 1, \dots, M,
$$
where $\mathbb{G}$ denotes the elastic Green tensor defined in \eqref{eq:Greentensor}. Then $A$ is symmetric positive definite. Furthermore, if $M=1$, then $\kappa_2(A)=1$.   For fixed $M\ge2$, with $\rho :=  k_p \min_{i \neq j} \|\mathbf{x}_i - \mathbf{x}_j\|$,  the condition number of $A$ satisfies
\begin{align*}
    \kappa_2(A) = 1 + \mathcal{O}\left(\frac{1}{\sqrt{\rho}}\right), \quad \text{ as } \rho \to \infty.
\end{align*}
\end{theorem}
\begin{proof}  
The imaginary part of the Green tensor \eqref{eq:Greentensor} is given by
$$
\Im \G(\x,\y)
=
\frac{k_s^2}{4\omega^2}J_0(k_s|\x-\y|)I_2
+
\frac{1}{4\omega^2}\nabla_\x\nabla_\x^\top
\left[
J_0(k_s|\x-\y|)-J_0(k_p|\x-\y|)
\right].
$$
The symmetry of $A$ follows immediately from the relation
$
\Im \G(\x_i,\x_j)=\Im \G(\x_j,\x_i)^\top
$.

We next show that $A$ is positive definite. For any vector
$
\mathbf v=(v_1,\dots,v_{2M})^\top\in\mathbb R^{2M},
$
let 
$
\mathbf v_i=
(
v_{2i-1},\,
v_{2i}
)^\top
\in\mathbb R^2,
$ for $i=1,\dots,M,$ so that
$
\mathbf v=(\mathbf v_1^\top,\dots,\mathbf v_M^\top)^\top
$.
We consider
$$
\mathbf v^\top A\mathbf v
=
\sum_{i,j=1}^M
\mathbf v_i\cdot \Im \G(\x_i,\x_j)\mathbf v_j .
$$
Using the integral representation for the Bessel function:
$$
J_0(k|\x-\y|)
=
\frac{1}{2\pi}
\int_{S}
e^{\mathrm{i}k\mathbf d\cdot(\x-\y)}\,ds(\mathbf d),
\quad 
\nabla_\x\nabla_\x^\top J_0(k|\x-\y|)
=
-\frac{k^2}{2\pi}
\int_{S}
\mathbf d\mathbf d^\top
e^{\mathrm{i}k\mathbf d\cdot(\x-\y)}\,ds(\mathbf d),
$$
where $S := \{ \mathbf d\in \mathbb{R}^2: |\mathbf d|=1\}$, and 
the fact that
$
I_2-\mathbf d\mathbf d^\top=\mathbf d^\perp(\mathbf d^\perp)^\top,
\,
\mathbf d^\perp=(-d_2,d_1)^\top,
$
we obtain
$$
\Im \G(\x,\y)
=
\frac{1}{8\pi\omega^2}
\int_{S}
\left[
k_s^2\mathbf d^\perp(\mathbf d^\perp)^\top e^{\mathrm{i}k_s\mathbf d\cdot(\x-\y)}
+
k_p^2\mathbf d\mathbf d^\top e^{\mathrm{i}k_p\mathbf d\cdot(\x-\y)}
\right]ds(\mathbf d).
$$
That leads to
\begin{align*}
\mathbf v^\top A\mathbf v
&=
\frac{1}{8\pi\omega^2}
\int_{S}
{k_s^2
\sum_{i,j=1}^M
(\mathbf d^\perp\cdot \mathbf v_i)
(\mathbf d^\perp\cdot \mathbf v_j)
e^{\mathrm{i}k_s\mathbf d\cdot(\x_i-\x_j)}
+
k_p^2
\sum_{i,j=1}^M
(\mathbf d\cdot \mathbf v_i)
(\mathbf d\cdot \mathbf v_j)
e^{\mathrm{i}k_p\mathbf d\cdot(\x_i-\x_j)}
\,} ds(\mathbf d) 
\\
&=
\frac{1}{8\pi\omega^2}
\int_{S}
k_s^2
\left(\sum_{j=1}^M
(\mathbf d^\perp\cdot \mathbf v_j)
e^{-\mathrm{i}k_s\mathbf d\cdot\x_j}\right)
\overline{\left(\sum_{j=1}^M
(\mathbf d^\perp\cdot \mathbf v_j)
e^{-\mathrm{i}k_s\mathbf d\cdot\x_j}\right)}
\\
&\hspace{2.cm}+
k_p^2
\left(\sum_{j=1}^M
(\mathbf d\cdot \mathbf v_j)
e^{-\mathrm{i}k_p\mathbf d\cdot \x_j} \right)
\overline{
\left(\sum_{j=1}^M
(\mathbf d\cdot \mathbf v_j)
e^{-\mathrm{i}k_p\mathbf d\cdot \x_j} \right)}
\,\,ds(\mathbf d)
\\
&=
\frac{1}{8\pi\omega^2}
\int_{S}
k_s^2
\left|
\sum_{j=1}^M
(\mathbf d^\perp\cdot \mathbf v_j)
e^{-\mathrm{i}k_s\mathbf d\cdot \x_j}
\right|^2
+
k_p^2
\left|
\sum_{j=1}^M
(\mathbf d\cdot \mathbf v_j)
e^{-\mathrm{i}k_p\mathbf d\cdot \x_j}
\right|^2
 \, ds(\mathbf d) \ge 0.
\end{align*}
Thus, $A$ is positive semidefinite. 
Moreover, $\mathbf{v}^\top A \mathbf{v} = 0$ implies that
\begin{align}
\sum_{j=1}^M
(\mathbf d\cdot \mathbf v_j)
e^{-\mathrm{i}k_p\mathbf d\cdot \x_j}=0,
\qquad
\sum_{j=1}^M
(\mathbf d^\perp\cdot \mathbf v_j)
e^{-\mathrm{i}k_s\mathbf d\cdot \x_j}=0, \quad  \forall \mathbf d \in S.
    \label{eq:v0}
\end{align}
As in \eqref{eq:u_sum_in_G}, define the radiating field \(\mathbf w(\mathbf x)=\sum_{j=1}^M\mathbb G(\mathbf x,\mathbf x_j)\mathbf v_j\). Its compressional and shear far-field patterns have the  form
(see, e.g., \cite[Eqs.~(2.9)--(2.10)]{CMAMP404311})
\[
\begin{aligned}
\mathbf w_p^\infty(\mathbf d)
&=\frac{e^{\mathrm i\pi/4}}{(\lambda+2\mu)\sqrt{8\pi k_p}}\,
\mathbf d\sum_{j=1}^M(\mathbf d\cdot\mathbf v_j)
                e^{-\mathrm i k_p\mathbf d\cdot\mathbf x_j}, \quad
\mathbf w_s^\infty(\mathbf d)
 =\frac{e^{\mathrm i\pi/4}}{\mu\sqrt{8\pi k_s}}\,
\mathbf d^\perp\sum_{j=1}^M(\mathbf d^\perp\cdot\mathbf v_j)
                e^{-\mathrm i k_s\mathbf d\cdot\mathbf x_j}.
\end{aligned}
\]
The identities \eqref{eq:v0} imply that
$\mathbf w_p^\infty(\mathbf d)=\mathbf w_s^\infty(\mathbf d)=\mathbf 0$
for every $\mathbf d\in S$.   Choose $R>\max_j|\x_j|$, so that $B_R(0)$
is a disk containing the sources. Outside   \(\overline{B_R(0)}\), the compressional and shear parts of \(\mathbf w\) satisfy the homogeneous Helmholtz equations at wavenumbers \(k_p\) and \(k_s\), respectively. Rellich’s lemma applied componentwise gives \(\mathbf w=\mathbf 0\) there. Each term \(\mathbb G(\cdot,\mathbf x_j)\mathbf v_j\) is real analytic away from \(\mathbf x_j\). Hence \(\mathbf w\) vanishes throughout the connected set \(\mathbb R^2\setminus\{\mathbf x_1,\ldots,\mathbf x_M\}\). 
Applying the Navier operator \eqref {eq:navier} gives 
\[
\sum_{j=1}^{M}\mathbf v_j\,\delta_{\mathbf x_j}=0.
\]
Since the sources are distinct, testing with a smooth function
equal to one at $\x_j$ and zero at all other sources gives
$\mathbf v_j=\mathbf 0$ for each $j$. Hence $\mathbf v=\mathbf 0$,
and $A$ is symmetric positive definite.

Next, we consider the condition number $\kappa_2(A)$. On the diagonal,
$$
A_{ii}
=\alpha I_2,
\qquad
\alpha:=\frac{k_s^2+k_p^2}{8\omega^2}>0.
$$
If $M=1$, we have $A = \alpha I_2$ and hence $\kappa_2(A)=1$.  For $M\ge2$, 
let
$
d_0=\min_{i\ne j}\|\x_i-\x_j\|$ and $
\rho=k_p d_0.
$
Using the fact that $0<k_p<k_s$ and the asymptotics of the Bessel functions,
$
J_n(t)=\mathcal{O}(t^{-1/2}),
\,  t\to\infty,
$ 
the off-diagonal blocks satisfy
$$
\|A_{ij}\|_2
=
\mathcal{O}\left(
\frac{1}{\sqrt{k_s d_0}}
+
\frac{1}{\sqrt{k_p d_0}}
\right)\, 
=
\mathcal{O}\left(\frac{1}{\sqrt{\rho}}\right), \quad \text{ for }  i\ne j.
$$
Hence, there exists a constant $C_0>0$, independent of $\rho$, such that
$
\|A_{ij}\|_2\le C_0\rho^{-1/2}, \, i\ne j,
$
for sufficiently large $\rho$. Write
$
A=\alpha I_{2M}+E,
$
where $E_{ii}=0$ and $E_{ij}=A_{ij}$ for $i\ne j$. Then
$$\|E\|_2\le   \max_{1\le i\le M}\sum_{j\ne i}\|A_{ij}\|_2
\le C\rho^{-1/2},\, \quad \text{ with } C:=(M-1)C_0.
$$
It follows that
$$
\alpha-C\rho^{-1/2}
\le \lambda_{\min}(A)
\le \lambda_{\max}(A)
\le \alpha+C\rho^{-1/2}.
$$
Therefore,  
$$
1\leq \kappa_2(A)
\le
\frac{\alpha+C\rho^{-1/2}}
{\alpha-C\rho^{-1/2}}
=
1+\mathcal{O}\left(\rho^{-1/2}\right),
\qquad \text{ as } \rho\to\infty. \qedhere
$$
\end{proof}

\begin{remark}
    By  Theorem \ref{thm:Aspd}, the matrix $A^{(n)}$ arising in the reconstruction algorithm is symmetric positive definite. Hence,  the linear system $A^{(n)}\mathbf{p}^{(n)}={b}^{(n)}$
for recovering the source polarizations at each step $n$ is uniquely solvable. 
The theorem also shows that the conditioning improves as the source
separation increases. 
For moderate to large separations relative to the wavelength, one can estimate
$$
\kappa_2(A)
\le
\frac{1+c\,\rho^{-1/2}}
{1-c\,\rho^{-1/2}},
$$
provided $c\,\rho^{-1/2}<1$, where $c>0$ is independent of $\rho$, and one may take
$
c
=
2(M-1)\sqrt{\frac{2}{\pi}}\,
\frac{\left(k_s/k_p\right)^{3/2}+1}
{\left(k_s/k_p\right)^2+1}.
$ 
Developing sharper conditioning bounds in the moderate separation regime, and hence less conservative estimates of the minimum source separation $\rho$, is an important direction for future work. Although we restrict our attention to sufficiently separated sources, as is common in the related literature, we note for completeness that the condition number deteriorates as $\rho\to0$; for instance, $\kappa_2(A)=\mathcal{O}(\rho^{-2})$  in the two-source case.
\end{remark}

We conclude this section by extending   the inversion method to sources with possibly complex-valued polarization vectors of varying magnitudes. To this end, we define the following imaging functions:
\begin{align}
  &  \widetilde{I^\text{re}_{s }}(\z) : = \left|  \Re I(\z,\mathbf{e}_1) \right|^s  +\left|  \Re I(\z,\mathbf{e}_2) \right|^s,\\
  &  \widetilde{I^\text{im}_{s }}(\z) : = \left|  \Im I(\z,\mathbf{e}_1) \right|^s  +\left|  \Im I(\z,\mathbf{e}_2) \right|^s.
\end{align}
By Lemma \ref{lemma:sum}, $\Re I(\z,\mathbf{e}_l) = \sum_{j=1}^N\Re \p_j \cdot \Im \G(\x_j,\z)\mathbf{e}_l$ and $\Im I(\z,\mathbf{e}_l) = \sum_{j=1}^N\Im \p_j \cdot \Im \G(\x_j,\z)\mathbf{e}_l$  for $l=1,2$.  Since $\Re \p_j$ and $\Im \p_j$ are in $\R^2$, the analysis previously established for $ \widetilde{I_{s }}(\z)$ extends naturally to the functions $\widetilde{I^\text{re}_{s }}(\z)$ and $ \widetilde{I^\text{im}_{s }}(\z)$. 

With that, we can apply Algorithm~\ref{alg:step_reconstruction} to iteratively update the imaging function  $\widetilde{I^\text{re}_{s }}(\z)$ to determine source locations $\x_j$ and real polarization parts $\Re \p_j$.  An independent and similar process is applied to $\widetilde{I^\text{im}_{s }}(\z)$ to recover $\Im \p_j$ and also $\x_j$. The full polarization $\p_j$ is then reconstructed at each computed $\x_j$, by combining its recovered real and imaginary parts (or taking the single recovered part if $\x_j$ appears in only one process). 


\subsection{Stability estimate}
\label{se:stability}
We now analyze the robustness of our method in the presence of noisy data. 
Suppose the noisy boundary measurements satisfy the following relative perturbation estimates:
\begin{align*}
  &  \|\u(\x)- \u_{\delta }(\x)\|_{L^2(\partial \Omega)} \leq \delta_1\|\u(\x)\|_{L^2(\partial \Omega)},\\
  &  \| \nabla\times \u(\x) -  \nabla\times\u_{\delta }(\x)\|_{L^2(\partial \Omega)} \leq \delta_2\| \nabla\times\u(\x)\|_{L^2(\partial \Omega)},\\
  &  \| \nabla\cdot \u(\x) -  \nabla\cdot\u_{\delta }(\x)\|_{L^2(\partial \Omega)} \leq \delta_3\| \nabla\cdot\u(\x)\|_{L^2(\partial \Omega)},
\end{align*}
for some positive constants $\delta_1, \delta_2, \delta_3$ representing the respective noise levels, with no prescribed relation among them. We also set $\delta := \max\{\delta_1, \delta_2, \delta_3\}$. The following theorem provides a stability estimate for the imaging functions under these data perturbations.
\begin{theorem}
\label{theo:stability}
Let $I^\delta(\z,\q)$ denote the base function $I(\z,\q)$ evaluated using the noisy boundary data. For any sampling point $\z\in \R^2$, fixed exponent $s\ge 1$, and fixed nonzero test vector $\q\in\R^2$,
\begin{align}
    \left| |I(\z,\q)|^s - |I^\delta(\z,\q)|^s\right|\leq C_1\delta, \quad \text{ as } \delta\rightarrow 0,\label{eq:stability}
\end{align}
for some constant $C_1>0$ independent of  $\z$ and the noise levels $\delta_1,\delta_2,\delta_3$. As a result, let $\widetilde{I^\delta_s}(\z)$ denote the noisy imaging function corresponding to $\widetilde{I_s}(\z)$, we obtain
\begin{align*}
      \left|  \widetilde{I_s}(\z) -  \widetilde{I^\delta_s}(\z)\right|\leq C_2\delta, \quad \text{ as } \delta\rightarrow 0,
\end{align*}
for some constant  $C_2>0$ independent of  $\z$ and  the noise levels. Similar stability estimates hold for the imaging functions $\widetilde{I^\text{re}_{s }}(\z)$ and $ \widetilde{I^\text{im}_{s }}(\z)$. 
\end{theorem}

\begin{proof} 
We define the Green’s tensor functions:
\begin{align*}
{\Psi}_1(\mathbf{x},\mathbf{z},\mathbf{q}) &:= \mu \left[ \nabla_\mathbf{x} \times (\Im \mathbb{G}(\mathbf{x},\mathbf{z})\mathbf{q}) \times \boldsymbol{\nu}(\mathbf{x}) \right] + (2\mu+\lambda)  (\nabla_\mathbf{x} \cdot \Im \mathbb{G}(\mathbf{x},\mathbf{z})\mathbf{q})\boldsymbol{\nu}(\mathbf{x}), \\
{\Psi}_2(\mathbf{x},\mathbf{z},\mathbf{q}) &:= \mu (\Im \mathbb{G}(\mathbf{x},\mathbf{z})\mathbf{q}) \times \boldsymbol{\nu}(\mathbf{x}), \quad
{\Psi}_3(\mathbf{x},\mathbf{z},\mathbf{q}) := -(2\mu+\lambda)  (\Im \mathbb{G}(\mathbf{x},\mathbf{z})\mathbf{q}) \cdot \boldsymbol{\nu}(\mathbf{x}).
\end{align*}
Then we can obtain
$$I(\mathbf{z},\mathbf{q}) - I^\delta(\mathbf{z},\mathbf{q}) = \int_{\partial \Omega} \left[ (\mathbf{u} - \mathbf{u}_\delta) \cdot {\Psi}_1 + \nabla\times(\mathbf{u} - \mathbf{u}_\delta) {\Psi}_2 + \nabla\cdot(\mathbf{u} - \mathbf{u}_\delta) \Psi_3 \right] ds(\mathbf{x}).$$
For $i=1,2,3$, let
$
K_i:=
\sup_{\z\in\mathbb R^2}
\|\Psi_i(\cdot,\z,\q)\|_{L^2(\partial\Omega)}.
$
By the integral representation in the proof of Theorem~\ref{thm:Aspd},
$\Im\G$ and its first derivatives in $\x$ are uniformly bounded.
Thus, the constants $K_i$ are finite and independent of $\z$ and the noise levels.
 By the Cauchy--Schwarz inequality,
\begin{align}
    |I(\mathbf{z},\mathbf{q}) - I^\delta(\mathbf{z},\mathbf{q})| 
    &\le K_1 \|\mathbf{u} - \mathbf{u}_\delta\|_{L^2(\partial\Omega)} + K_2 \|\nabla\times\mathbf{u} - \nabla\times\mathbf{u}_\delta\|_{L^2(\partial\Omega)} \notag \\
    &\quad + K_3 \|\nabla\cdot\mathbf{u} - \nabla\cdot\mathbf{u}_\delta\|_{L^2(\partial\Omega)}.\label{eq:stab1}
\end{align}
Applying the relative noise perturbation assumptions to \eqref{eq:stab1} yields
\begin{align*}
    |I(\mathbf{z},\mathbf{q}) - I^\delta(\mathbf{z},\mathbf{q})| 
    &\le \max\{\delta_1,\delta_2,\delta_3\} \left( K_1 \|\mathbf{u}\|_{L^2(\partial\Omega)} + K_2 \|\nabla\times\mathbf{u}\|_{L^2(\partial\Omega)} + K_3 \|\nabla\cdot\mathbf{u}\|_{L^2(\partial\Omega)} \right) \\
    &= C_0 \delta,
\end{align*}
where $C_0:=K_1 \|\mathbf{u}\|_{L^2(\partial\Omega)} + K_2 \|\nabla\times\mathbf{u}\|_{L^2(\partial\Omega)} + K_3 \|\nabla\cdot\mathbf{u}\|_{L^2(\partial\Omega)} > 0$ is finite and independent of the noise levels and $\z$. As a result, 
\begin{align}
    \left||I(\mathbf{z},\mathbf{q})| - |I^\delta(\mathbf{z},\mathbf{q})|\right| \le |I(\mathbf{z},\mathbf{q}) - I^\delta(\mathbf{z},\mathbf{q})| \le C_0 \delta.
    \label{eq:IIdeltaC0}
\end{align}
Moreover, applying the same Cauchy--Schwarz estimate to $I(\z,\q)$ gives
\begin{align}
    |I(\mathbf{z},\mathbf{q})| \le C_0.
    \label{eq:IleC0}
\end{align}
Hence,
\begin{align}
    |I^\delta(\mathbf{z},\mathbf{q})| \le |I(\mathbf{z},\mathbf{q})| +  |I(\mathbf{z},\mathbf{q}) - I^\delta(\mathbf{z},\mathbf{q})|  \le    C_0 (1+\delta). 
    \label{eq:IdeltaleC0}
\end{align}

For fixed $s\geq1$, applying the inequality
$\vert{}a^s - b^s\vert{} \le s \max\{a, b\}^{s-1} \vert{}a - b\vert{} $ for any
$a,b\geq 0$, with $a = |I(\mathbf{z},\mathbf{q})|$ and $b = |I^\delta(\mathbf{z},\mathbf{q})|$, and using the estimates \eqref{eq:IIdeltaC0}--\eqref{eq:IdeltaleC0}, we obtain
\begin{align*}
     \left| |I(\mathbf{z},\mathbf{q})|^s - |I^\delta(\mathbf{z},\mathbf{q})|^s \right| \leq \delta s(1+\delta)^{s-1}C_0^s.
\end{align*}
Thus, $\left||I(\z,\q)|^s-|I^\delta(\z,\q)|^s\right|=\mathcal{O}(\delta)$ as $\delta\to0$. In particular, for $0<\delta\leq 1$,
\begin{align}
     \left| |I(\mathbf{z},\mathbf{q})|^s - |I^\delta(\mathbf{z},\mathbf{q})|^s \right| \leq \delta C_1,
     \label{eq:stab_est}
\end{align}
where $C_1 := \frac{s}{2}(2C_0)^s > 0$ is finite and independent of the noise levels and $\z$. 

Finally, applying \eqref{eq:stab_est} with $\q=\mathbf e_1$ and $\q=\mathbf e_2$ and adding the bounds gives the stated estimate for $\widetilde{I_s}(\z)$.
A similar argument applies to $\widetilde{I^\text{re}_{s }}(\z)$ and $ \widetilde{I^\text{im}_{s }}(\z)$.
 \end{proof}
\section{Numerical results }
\label{sec:numerics}
In this section, we present numerical tests to demonstrate the performance of the proposed method for reconstructing elastic sources. All simulations were performed in MATLAB R2023a on an Apple M2 CPU. Unless otherwise stated, the sampling domain is $[-2,2]^2$, which contains all unknown sources. The domain is uniformly discretized using 256 sampling points in each coordinate direction, corresponding to a step size of approximately $0.016$. We set the angular frequency to $\omega=15$, and the Lam\'e parameters to $\mu=0.50$ and $\lambda=0.25$, which give the shear and compressional wavenumbers $k_s=21.213$ and $k_p=13.416$, respectively. In the numerical results, we report computed source locations and polarization components to three decimal places and percentage errors and condition numbers to two.
 
The synthetic boundary data are generated using the representations in \eqref{eq:u_sum_in_G}. The data are measured on a circle of radius $20$ centered at the origin. The measurement points are parameterized by the polar angle $\phi$ and consist of $260$ uniformly distributed points over $[0,2\pi)$. 
 
To investigate the stability of the proposed method, we add random noise to the synthetic boundary data.  For simplicity, we consider the same noise level $\delta>0$ for all boundary measurements, which are perturbed according to
\begin{align*}
&\u_\delta
 := \u
+\delta\frac{\mathcal{N}_1}{\|\mathcal{N}_1\|_{2}}
\|\u\|_{2}, \quad
\nabla\times\u_\delta
 := \nabla\times\u
+\delta\frac{\mathcal{N}_2}{\|\mathcal{N}_2\|_{2}}
\|\nabla\times\u\|_{2}, \\
&\nabla\cdot\u_\delta
 := \nabla\cdot\u
+\delta\frac{\mathcal{N}_3}{\|\mathcal{N}_3\|_{2}}
\|\nabla\cdot\u\|_{2},
\end{align*}
where $\| \cdot \|_2$ is the Euclidean norm.
Here, $\mathcal{N}_j=\mathbf{a}_j+\mathrm{i}\mathbf{b}_j$, $j=1,2,3$, are complex-valued random perturbations, where the entries of $\mathbf{a}_j$ and $\mathbf{b}_j$ are independently and uniformly distributed on $[-1,1]$. In most of our tests, we consider the noise level $\delta=10\%$.

\begin{figure}[h!]
    \centering
         \begin{subfigure}{.3\textwidth}
        \centering
        \includegraphics[width=0.95\textwidth]{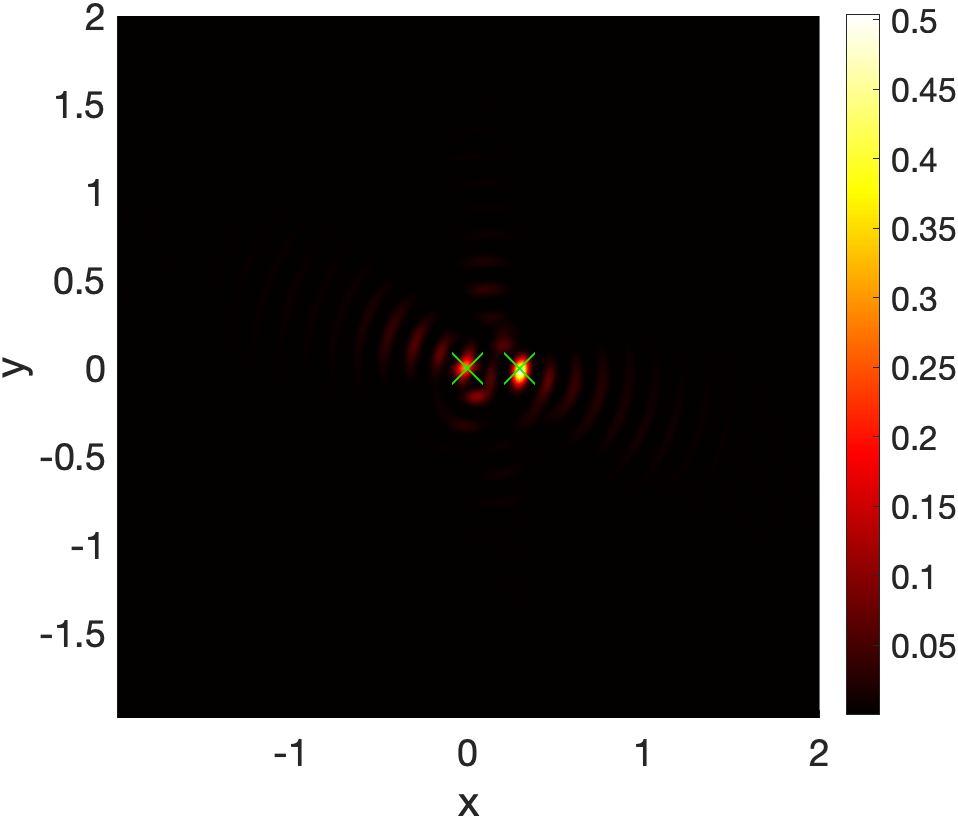}
         \caption{$d=0.3$}
        \end{subfigure}
        \begin{subfigure}{.3\textwidth}
        \centering
        \includegraphics[width=0.95\textwidth]{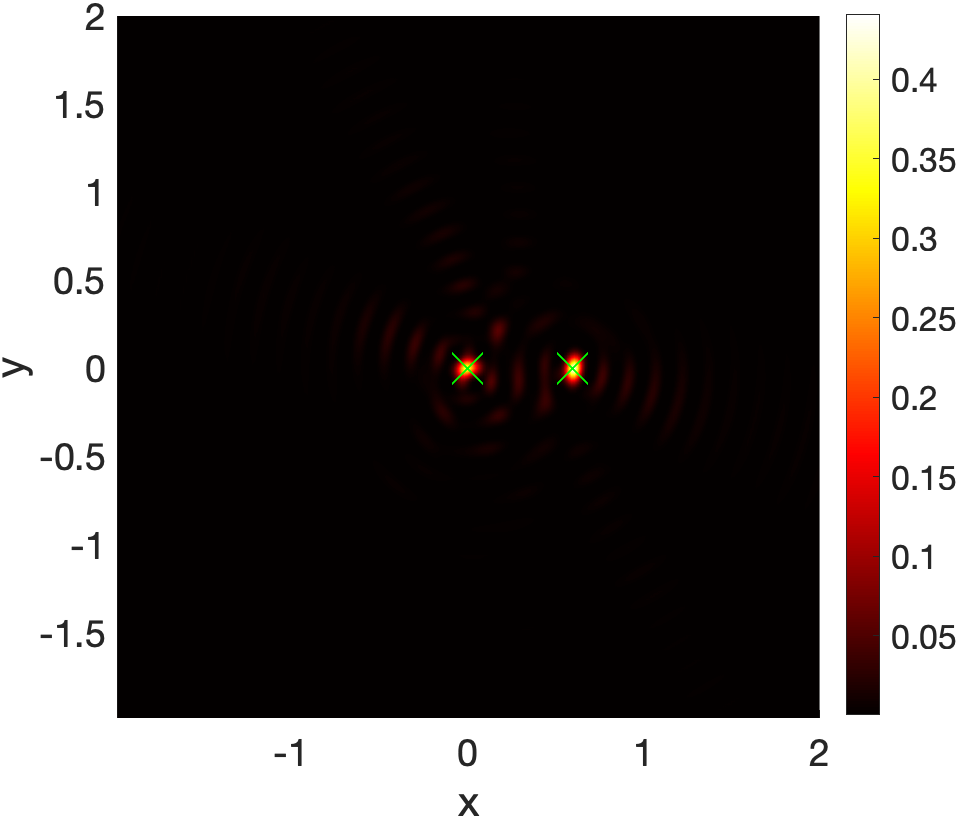}
         \caption{$d=0.6$}
        \end{subfigure}
        \begin{subfigure}{.3\textwidth}
        \centering
        \includegraphics[width=0.95\textwidth]{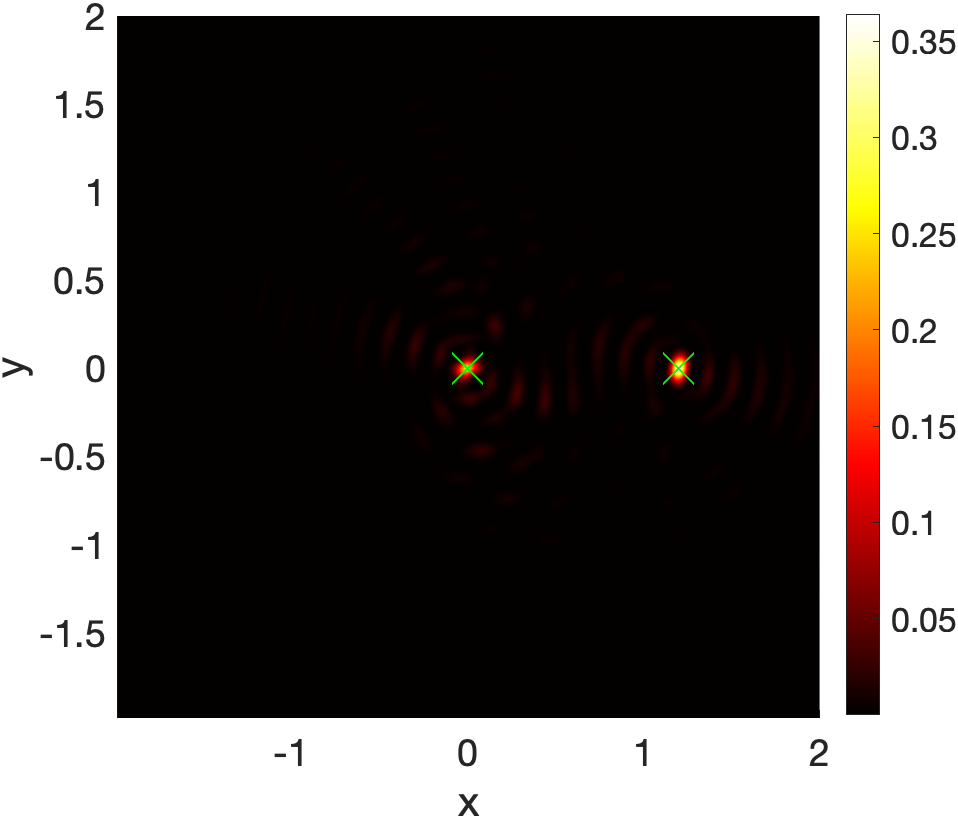}
         \caption{$d=1.2$}
        \end{subfigure}
    \caption{Reconstruction of two sources in Table~\ref{tab:2pt_comp} 
    with comparable polarization magnitudes at different source separations $d$  under $10\%$ random noise. The panels show
$\widetilde{I^{\mathrm{re}}_{4}}(\z)$ for separations $d=0.3$, $0.6$, and
$1.2$, with green crosses marking the true source locations.
The proposed method  can resolve the two sources when their separation is about one shear wavelength ($\lambda_s \approx 0.3$).
}
    \label{fig:2so_comp}
\end{figure}

We begin by examining two sources with real-valued polarization vectors
of comparable magnitude at different separations.  As shown in
Table~\ref{tab:2pt_comp} and Figure~\ref{fig:2so_comp}, the proposed
method uses the imaging function $\widetilde{I^\text{re}_{4 }}(\z)$ 
to locate  sources accurately. Using the Euclidean norm, we report the location error relative to the source separation  and the relative polarization error as percentages.

For polarization recovery,  we compare our results with those obtained using the approximation
from~\cite{Nguyen_2024}, which assumes that the sources are well separated
relative to the wavelengths. We refer to this as the \textit{far-separation
approximation}.
In the present two-dimensional elastic setting, the proposed
linear system yields substantially more accurate polarization estimates than
the far-separation approximation. At the smallest separation, $d=0.3$, which is approximately one shear
wavelength ($\lambda_s\approx0.3$) and less than one pressure wavelength
($\lambda_p\approx0.5$), the linear system recovers  polarization
vectors under $10\%$ random noise with relative errors below $10\%$. 
The condition numbers of the resulting systems also remain small, with values below $3$ in  our numerical tests.

\begin{table}[h!]
\centering
\resizebox{\textwidth}{!}{
\begin{tabular}{c c c c c cc ccc}
\toprule
\multirow{3}{*}{$d$}
& \multirow{3}{*}{True location}
& \multirow{3}{*}{Computed location}
& \multirow{3}{*}{$E_{\rm loc}$ (\%)}
& \multirow{3}{*}{True $\mathbf p$}
& \multicolumn{5}{c}{Polarization recovery} \\
\cmidrule(lr){6-10}
&&&&&
\multicolumn{2}{c}{Far-separation approximation }
& \multicolumn{3}{c}{Linear system approach} \\
\cmidrule(lr){6-7}
\cmidrule(lr){8-10}
&&&&&
Computed $\mathbf p$
& Rel. error (\%)
& Computed $\mathbf p$
& Rel. error (\%)
& $\kappa_2(A)$ \\
\midrule

\multirow{2}{*}{0.3}
& $(0.3,0)$ & $(0.297,-0.016)$ & 5.43
& $(1,\,2)$
& $(0.489,\,2.406)$ & 29.17
& $(0.874,\,1.959)$ & 5.92
& \multirow{2}{*}{2.35} \\

& $(0,0)$ & $(-0.016,0)$ & 5.33
& $(2,\,1)$
& $(1.759,\,1.780)$ & 36.52
& $(1.890,\,0.966)$ & 5.14
& \\

\midrule

\multirow{2}{*}{0.6}
& $(0.6,0)$ & $(0.609,0)$ & 1.50
& $(1,\,2)$
& $(1.102,\,2.298)$ & 14.09
& $(1.010,\,1.998)$ & 0.46
& \multirow{2}{*}{1.92} \\

& $(0,0)$ & $(0,0)$ & 0.00
& $(2,\,1)$
& $(2.048,\,1.583)$ & 26.15
& $(2.002,\,0.954)$ & 2.06
& \\

\midrule

\multirow{2}{*}{1.2}
& $(1.2,0)$ & $(1.203,0)$ & 0.25
& $(1,\,2)$
& $(0.800,\,2.209)$ & 12.95
& $(1.023,\,1.995)$ & 1.04
& \multirow{2}{*}{1.54} \\

& $(0,0)$ & $(0,0)$ & 0.00
& $(2,\,1)$
& $(1.881,\,1.430)$ & 19.96
& $(1.995,\,1.005)$ & 0.31
& \\

\bottomrule
\end{tabular}}
\caption{Reconstruction results for two  sources ($N=2$) in Figure~\ref{fig:2so_comp}  with comparable polarization magnitudes at different source separations $d$ under $10\%$ random noise.  }
\label{tab:2pt_comp}
\end{table}

\begin{figure}[h!]
    \centering
    \newcommand{\panel}[1]{%
        \includegraphics[trim={2mm 1mm 7mm 0mm},clip,width=.32\linewidth]{#1}}

    \begin{subfigure}{\linewidth}
        \centering
        \panel{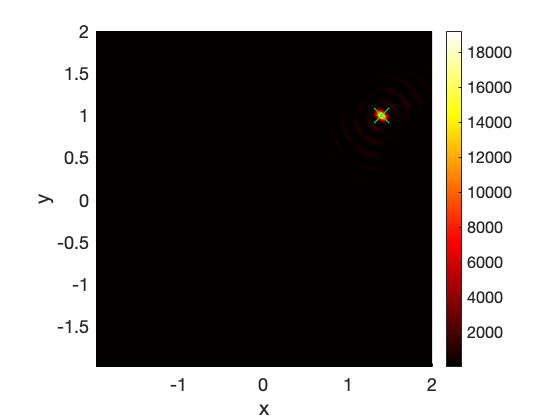}\hspace{.015\linewidth}%
        \panel{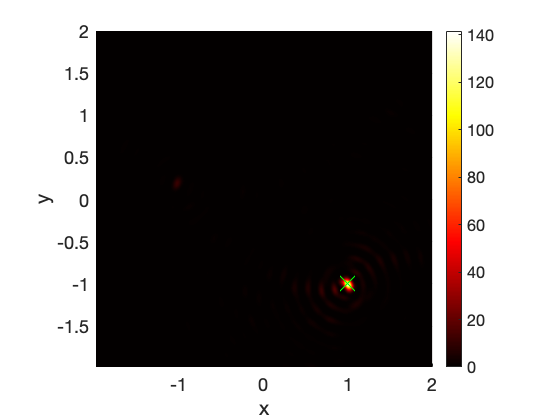}\hspace{.015\linewidth}%
        \panel{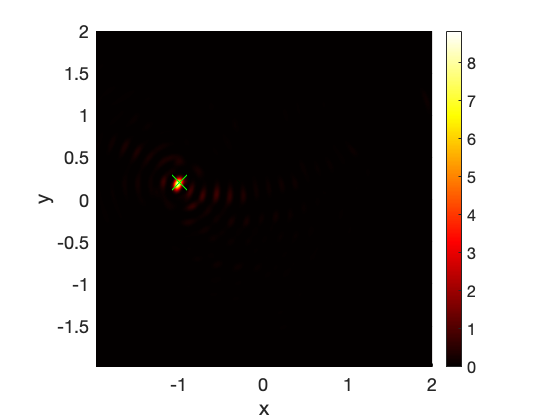}
        \caption{Real parts reconstruction}
        \label{fig:first}
    \end{subfigure}

    \vspace{0.2cm}
    \begin{subfigure}{\linewidth}
        \centering
        \panel{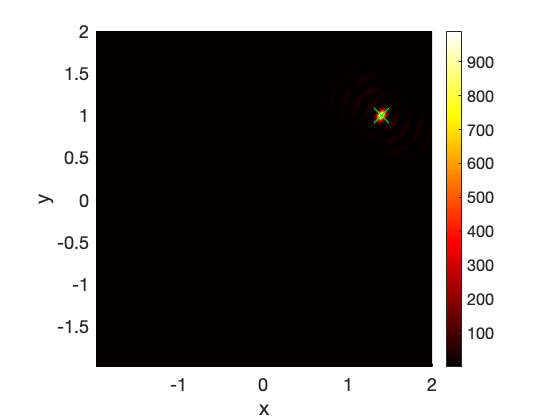}\hspace{.015\linewidth}%
        \panel{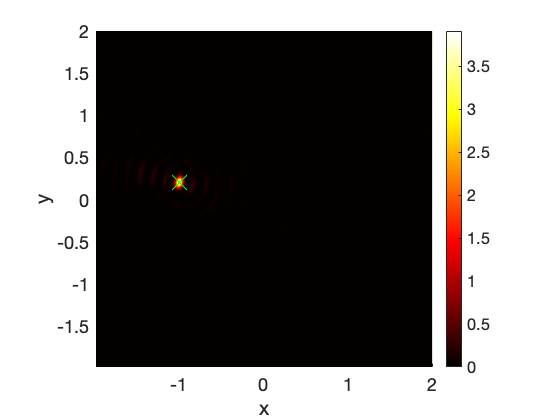}
        \caption{Imaginary parts reconstruction}
        \label{fig:second}
    \end{subfigure}
    \caption{Reconstruction of three sources ($N=3$) in Table~\ref{tab:multiple_sources_10noise}  with varying
    polarization magnitudes under $10\%$ random noise. Rows (a) and (b) show the imaging functions
$\widetilde{I^{\mathrm{re}}_{4}}(\z)$  and  $\widetilde{I^{\mathrm{im}}_{4}}(\z)$,
respectively, and their successive updates.  Results are shown in recovery order from left to right. Green crosses mark the true source locations. 
 }
    \label{fig:3pt}
\end{figure}

\begin{figure}[h!]
    \centering
    \includegraphics[width=5cm]{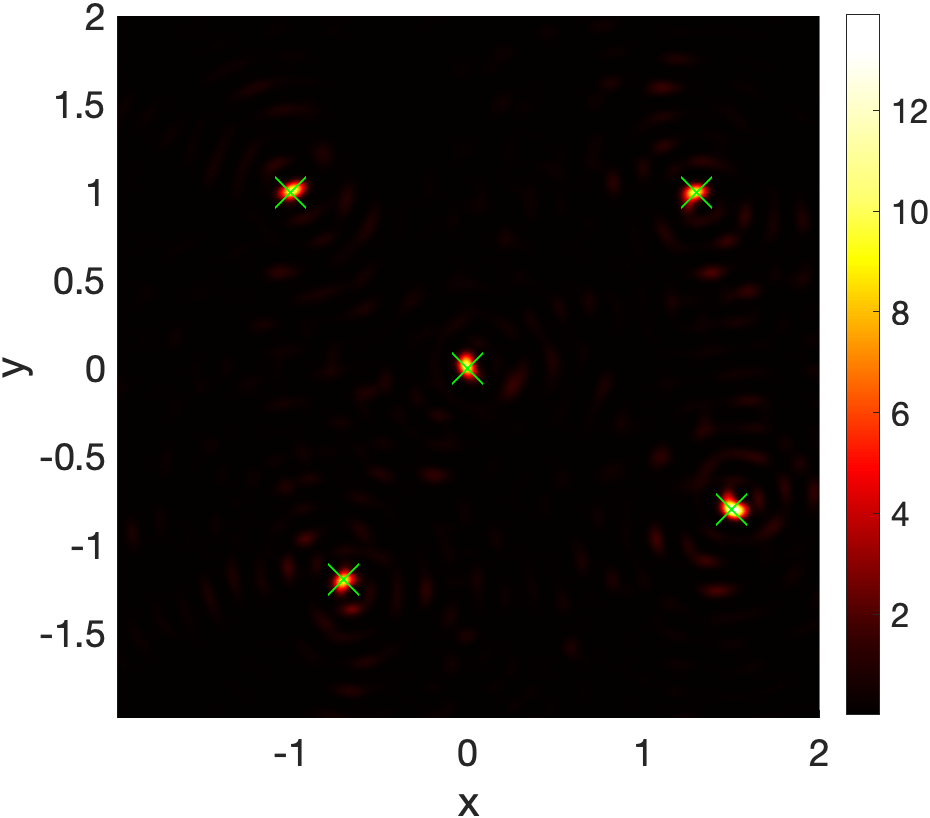}
    \caption{Reconstruction of  five sources ($N=5$) in
Table~\ref{tab:multiple_sources_10noise} with comparable polarization
magnitudes under $10\%$ random noise. The figure shows the imaging
function $\widetilde{I^{\mathrm{re}}_{4}}(\z)$, with green crosses marking
the true source locations.}
    \label{fig:5pt}
\end{figure}

\begin{figure}[h!]
    \centering
 
\newcommand{\panel}[2][11mm]{%
    \includegraphics[
        trim={#1 1mm 9mm 0mm}, 
        clip,
        height=3.5cm
    ]{#2}%
}
\begin{subfigure}{\linewidth}
    \centering
    \resizebox{\linewidth}{!}{%
        \panel{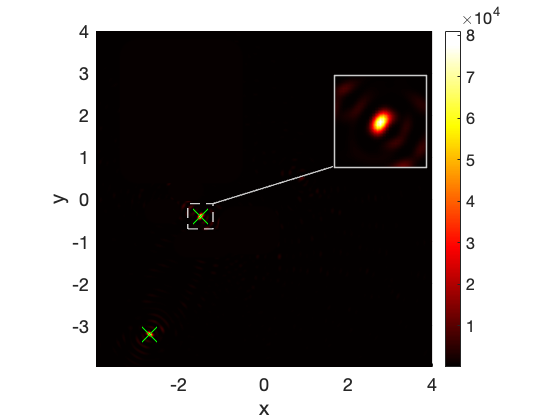}\hspace{-1.8mm}%
        \panel[25mm]{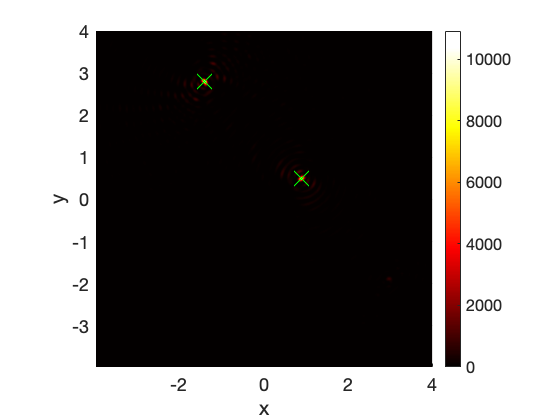}\hspace{-1.0mm}%
        \panel[25mm]{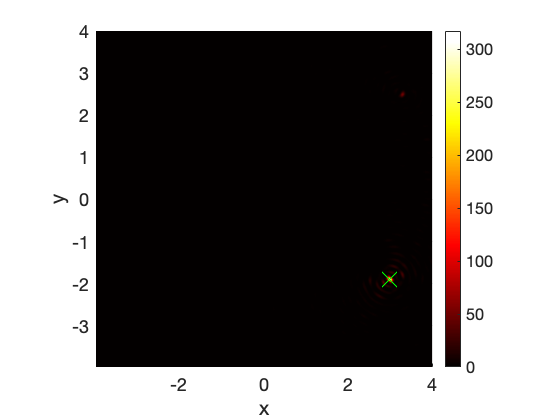}\hspace{-1.0mm}%
        \panel[25mm]{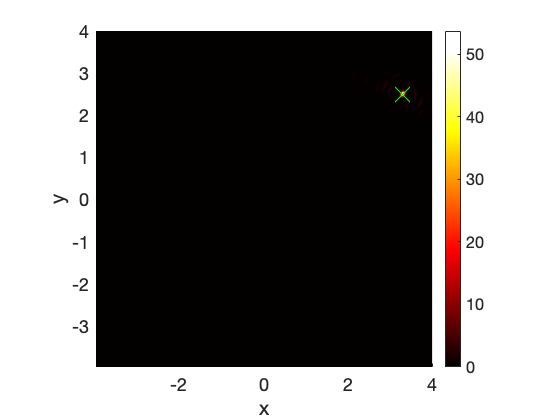}%
    }
    \caption{Real parts reconstruction}
    \label{fig:7re}
\end{subfigure}

      \vspace{0.2cm}
 \begin{subfigure}{\linewidth}
    \centering
    \resizebox{\linewidth}{!}{%
        \panel{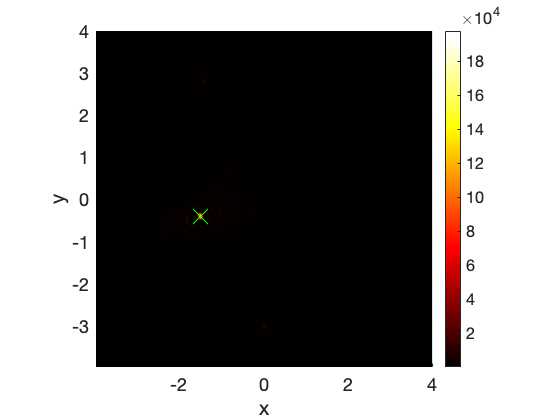}\hspace{-1.8mm}%
        \panel[25mm]{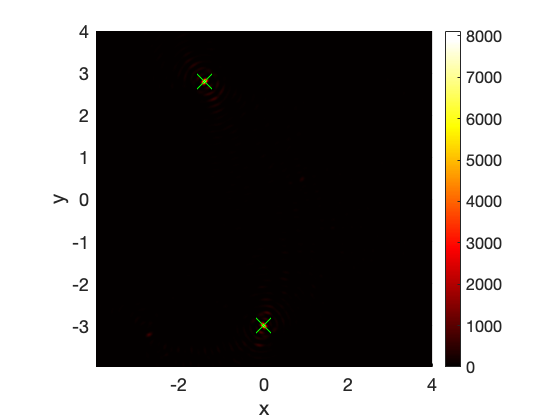}\hspace{-1.0mm}%
        \panel[25mm]{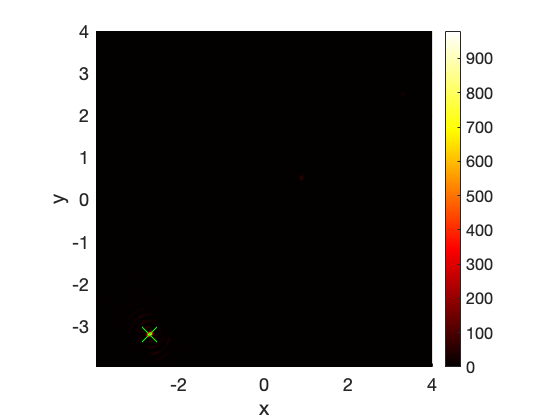}\hspace{-1.0mm}%
        \panel[25mm]{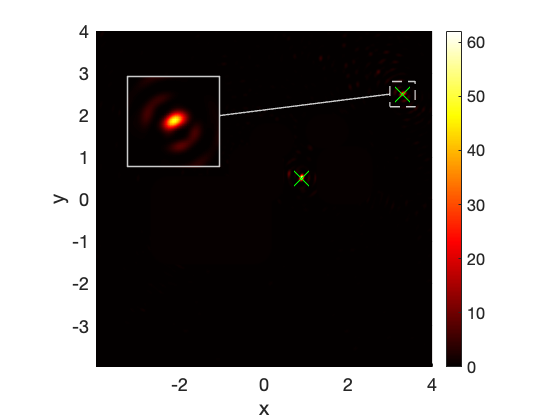}%
    }
    \caption{Imaginary parts reconstruction}
    \label{fig:7re}
\end{subfigure}
    \caption{Reconstruction of  seven sources ($N=7$) in
Table~\ref{tab:multiple_sources_10noise} with varying polarization
magnitudes under $10\%$ random noise. Rows (a) and (b) show the imaging
functions $\widetilde{I^{\mathrm{re}}_{4}}(\z)$ and
$\widetilde{I^{\mathrm{im}}_{4}}(\z)$, respectively, and their successive
updates. Results are shown in recovery order from left to right.  The insets magnify a peak from the first recovery step in (a) and one from the final recovery step in (b). 
Green crosses mark the true source locations. }
    \label{fig:7pt}
\end{figure}

We next consider more general configurations involving multiple sources.
The reconstructions are obtained by applying the imaging functions $\widetilde{I^{\mathrm{re}}_{4}}(\z)$ and $\widetilde{I^{\mathrm{im}}_{4}}(\z)$, together with their updates according to Algorithm~\ref{alg:step_reconstruction}.
Results for three-, five-, and seven-source configurations with $10\%$
random noise are summarized in Table~\ref{tab:multiple_sources_10noise}
and illustrated in Figures~\ref{fig:3pt}, \ref{fig:5pt} and~\ref{fig:7pt}. The plots are ordered according to the sequence in which the sources are identified. The five-source example tests recovery for real-valued polarizations of comparable magnitude, while the three- and seven-source examples involve sources with varying strengths and potentially complex-valued polarizations.  For the seven-source test, we enlarge the sampling domain to
$[-4,4]^2$ and increase the number of sampling points to $400$ in each coordinate direction, while keeping all other parameters unchanged.

With $10\%$ random noise added to the data, the method successfully
identifies all sources in the multiple-source tests in Table~\ref{tab:multiple_sources_10noise}, with absolute location errors
below $0.023$ and relative polarization errors below $10\%$.
Table~\ref{tab:multiple_sources_20noise} further shows that reconstruction
errors remain small even when the noise level is increased to $20\%$.  Taken together, these results demonstrate the method's effectiveness and
robustness in recovering the number of sources, their locations, and their
polarization vectors across different noise levels and challenging
configurations with complex-valued
polarizations or notably varying source strengths.

Furthermore, the proposed method is computationally inexpensive, with the total reconstruction time remaining within several minutes across all tests. We use the exponent $s=4$ throughout the numerical experiments. For the other tested values with $s\geq2$, the reconstructions showed little
variation. Once the base functions have been computed, changing $s$ requires only
reevaluating the imaging functions, allowing alternative exponents to
be tested rapidly.

\begin{table}[h!]
\centering
\resizebox{\textwidth}{!}{%
\begin{tabular}{c c c c c c}
\toprule
Case
& True location
& Computed location
& True $\mathbf{p}$
& Computed $\mathbf{p}$
& Rel. error (\%) \\
\midrule
\multirow{3}{*}{%
\begin{tabular}{@{}c@{}}
$N=3$\\
varying $|\mathbf{p}_j|$
\end{tabular}}
& $(1.4,\,1)$
& $(1.406,\,1.000)$
& $(-30+12\mathrm{i},\,26+15\mathrm{i})$
& $(-29.833+12.229\mathrm{i},\,26.320+14.792\mathrm{i})$
& 1.08 \\

&
$(1,\,-1)$
& $(1.000,\,-1.000)$
& $(7,\,-9)$
& $(6.955,\,-9.026)$
& 0.46 \\

&
$(-1,\,0.2)$
& $(-1.016,\,0.188)$
& $(-3+2\mathrm{i},\,-5+4\mathrm{i})$
& $(-3.072+1.953\mathrm{i},\,-4.850+3.857\mathrm{i})$
& 3.05 \\

\midrule

\multirow{5}{*}{%
\begin{tabular}{@{}c@{}}
$N=5$\\
comparable $|\mathbf{p}_j|$
\end{tabular}}
& $(-0.7,\,-1.2)$
& $(-0.703,\,-1.203)$
& $(3,\,4)$
& $(3.009,\,3.843)$
& 3.15 \\

&
$(1.5,\,-0.8)$
& $(1.516,\,-0.797)$
& $(4,\,-3)$
& $(3.968,\,-2.962)$
& 1.00 \\

&
$(-1,\,1)$
& $(-0.984,\,1.016)$
& $(-4,\,-3)$
& $(-3.861,\,-2.883)$
& 3.64 \\

&
$(0,\,0)$
& $(0.000,\,0.016)$
& $(-3,\,4)$
& $(-2.940,\,3.948)$
& 1.59 \\

&
$(1.3,\,1)$
& $(1.297,\,1.000)$
& $(4,\,3)$
& $(3.989 ,\, 2.803)$
& 3.95 \\

\midrule
\multirow{7}{*}{%
\begin{tabular}{@{}c@{}}
$N=7$\\
varying $|\mathbf{p}_j|$
\end{tabular}}
& $(-2.7,\,-3.2)$
& $(-2.700,\,-3.200)$
& $(-42+15\mathrm{i},\,38+11\mathrm{i})$
& $(-43.125+15.092\mathrm{i},\,37.272+10.765\mathrm{i})$
& 2.29 \\

& $(-1.5,\,-0.4)$
& $(-1.500,\,-0.400)$
& $(40-32\mathrm{i},\,45+60\mathrm{i})$
& $(37.860-32.312\mathrm{i},\,44.203+58.977\mathrm{i})$
& 2.78 \\

& $(-1.4,\,2.8)$
& $(-1.400,\,2.800)$
& $(23+21\mathrm{i},\,-25+20\mathrm{i})$
& $(23.498+21.390\mathrm{i},\,-25.413+21.889\mathrm{i})$
& 4.55 \\

& $(0,\,-3)$
& $(0.000,\,-3.000)$
& $(20\mathrm{i},\,-24\mathrm{i})$
& $(18.912\mathrm{i},\,-23.041\mathrm{i})$
& 4.64 \\

& $(0.9,\,0.5)$
& $(0.900,\,0.500)$
& $(25+4\mathrm{i},\,23+8\mathrm{i})$
& $(24.932+3.919\mathrm{i},\,22.492+7.564\mathrm{i})$
& 1.93 \\

& $(3,\,-1.9)$
& $(3.000,\,-1.900)$
& $(-11,\,10)$
& $(-10.523,\,9.706)$
& 3.77 \\

& $(3.3,\,2.5)$
& $(3.300,\,2.500)$
& $(5+7\mathrm{i},\,7+5\mathrm{i})$
& $(5.626+6.948\mathrm{i},\,7.127+4.939\mathrm{i})$
& 5.29 \\
\bottomrule
\end{tabular}%
}
\caption{Reconstruction results for source locations and polarization vectors in three-, five-, and seven-source configurations ($N=3,5,7$, respectively) with $10\%$ random noise.
The five-source case has real-valued polarization vectors of comparable
magnitude. The three- and seven-source cases include potentially complex-valued
polarization vectors of varying magnitudes.  Figures~\ref{fig:3pt}, \ref{fig:5pt}, and~\ref{fig:7pt}
show plots of the corresponding reconstructions.
}
\label{tab:multiple_sources_10noise}
\end{table}

\begin{table}[h!]
\centering
\resizebox{\textwidth}{!}{%
\begin{tabular}{c c c c c c}
\toprule
Case
& True location
& Computed location
& True $\mathbf{p}$
& Computed $\mathbf{p}$
& Rel. error (\%) \\
\midrule
\multirow{3}{*}{%
\begin{tabular}{@{}c@{}}
$N=3$\\
varying $|\mathbf{p}_j|$
\end{tabular}}
& $(1.4,\,1)$
& $(1.406,\,1.000)$
& $(-30+12\mathrm{i},\,26+15\mathrm{i})$
& $(-30.031+12.516\mathrm{i},\,26.107+14.826\mathrm{i})$
& 1.26 \\

& $(1,\,-1)$
& $(1.000,\,-1.000)$
& $(7,\,-9)$
& $(7.173,\,-8.879)$
& 1.85 \\

& $(-1,\,0.2)$
& $(-1.016,\,0.188)$
& $(-3+2\mathrm{i},\,-5+4\mathrm{i})$
& $(-3.053+1.925\mathrm{i},\,-4.843+3.777\mathrm{i})$
& 3.92 \\

\midrule
\multirow{5}{*}{%
\begin{tabular}{@{}c@{}}
$N=5$\\
comparable $|\mathbf{p}_j|$
\end{tabular}}
& $(-0.7,\,-1.2)$
& $(-0.703,\,-1.203)$
& $(3,\,4)$
& $(3.114,\,3.851)$
& 3.75 \\

& $(1.5,\,-0.8)$
& $(1.516,\,-0.797)$
& $(4,\,-3)$
& $(3.848,\,-2.845)$
& 4.34 \\

& $(-1,\,1)$
& $(-1.000,\,1.000)$
& $(-4,\,-3)$
& $(-3.990,\,-3.108)$
& 2.18 \\

& $(0,\,0)$
& $(0.000,\,0.016)$
& $(-3,\,4)$
& $(-2.881,\,3.934)$
& 2.71 \\

& $(1.3,\,1)$
& $(1.297,\,1.000)$
& $(4,\,3)$
& $(3.990,\,2.818)$
& 3.65 \\

\midrule
\multirow{7}{*}{%
\begin{tabular}{@{}c@{}}
$N=7$\\
varying $|\mathbf{p}_j|$
\end{tabular}}
& $(-2.7,\,-3.2)$
& $(-2.700,\,-3.200)$
& $(-42+15\mathrm{i},\,38+11\mathrm{i})$
& $(-42.663+14.772\mathrm{i},\,37.554+11.039\mathrm{i})$
& 1.40 \\

& $(-1.5,\,-0.4)$
& $(-1.500,\,-0.400)$
& $(40-32\mathrm{i},\,45+60\mathrm{i})$
& $(36.617-32.071\mathrm{i},\,43.155+57.460\mathrm{i})$
& 5.08 \\

& $(-1.4,\,2.8)$
& $(-1.400,\,2.800)$
& $(23+21\mathrm{i},\,-25+20\mathrm{i})$
& $(22.305+21.232\mathrm{i},\,-26.218+19.853\mathrm{i})$
& 3.20 \\

& $(0,\,-3)$
& $(0.000,\,-3.000)$
& $(20\mathrm{i},\,-24\mathrm{i})$
& $(19.066\mathrm{i},\,-23.153\mathrm{i})$
& 4.04 \\

& $(0.9,\,0.5)$
& $(0.900,\,0.500)$
& $(25+4\mathrm{i},\,23+8\mathrm{i})$
& $(23.768+3.522\mathrm{i},\,21.669+7.598\mathrm{i})$
& 5.46 \\

& $(3,\,-1.9)$
& $(3.000,\,-1.900)$
& $(-11,\,10)$
& $(-10.396,\,10.166)$
& 4.21 \\

& $(3.3,\,2.5)$
& $(3.300,\,2.520)$
& $(5+7\mathrm{i},\,7+5\mathrm{i})$
& $(4.650+7.365\mathrm{i},\,6.716+5.746\mathrm{i})$
& 7.77 \\
\bottomrule
\end{tabular}%
}
\caption{Reconstruction results for the same source configurations as in Table~\ref{tab:multiple_sources_10noise}, with $20\%$ random noise added to the data.}
\label{tab:multiple_sources_20noise}
\end{table}

\clearpage 
\section{Conclusions}
\label{se:conclusions}
This paper considers the inverse source problem of recovering multiple
elastic point sources from single-frequency boundary measurements and develops a new direct reconstruction method.
We introduce an elastic base functional, analyze the local behavior of the resulting imaging functions, and establish their stability with respect to noisy data. A linear system approach is proposed for determining source polarizations while accounting for interactions among multiple sources, without relying on a far-separation assumption. We establish its unique solvability for distinct source locations. 
Overall, the method provides a computationally inexpensive sequential
reconstruction procedure that accommodates possibly complex-valued source
polarizations and notably different source strengths.   Numerical experiments for several source configurations with different levels of random noise added to the data confirm the accuracy and robustness of the proposed method.

We provide an asymptotic characterization for the conditioning of the linear system and discuss an upper bound on its condition number. Numerical observations suggest that the actual condition numbers may be considerably smaller. Deriving sharper conditioning estimates in the moderate-separation regime, thereby obtaining less conservative requirements on the minimum source separation, remains an interesting direction for our future work. Developing quantitative stopping criteria for sequential reconstruction
is another promising direction for future research.

\subsection*{Declaration of AI use}
This research project was initiated in early 2025, and its main mathematical ideas, theoretical results, and computational methods were developed independently of artificial intelligence (AI) tools. AI tools (Gemini and ChatGPT) were used only during the final stage of manuscript preparation to improve the clarity and style of the manuscript and to assist in checking and refining the mathematical proofs. The authors carefully reviewed and verified all AI-assisted revisions and take full responsibility for the accuracy, originality, and integrity of the article.
\section*{Acknowledgments}
This work was partially supported by the National Science Foundation under Grant DMS-2208293.
{
\bibliographystyle{siam}
\bibliography{references}

@article{GriesmaierSchmiedecke2017,
  author  = {Griesmaier, Roland and Schmiedecke, Christian},
  title   = {A factorization method for multifrequency inverse source problems with sparse far field measurements},
  journal = {SIAM J. Imaging Sci.},
  year    = {2017},
  volume  = {10},
  number  = {4},
  pages   = {2119--2139}
}

@article{Liu2025,
title = {A Quantitative Sampling Method for Elastic and Electromagnetic Sources},
journal = { J. Comput. Phys.},
volume = {539},
pages = {114251},
year = {2025},
author = {X. Liu and Q. Shi},
}

@article{Badia2002,
title = {On an inverse source problem for the heat equation. {A}pplication to a pollution detection problem},
journal = { J. Inverse Ill-Posed Probl.},
volume = {10},
pages = {585--599},
number = {},
year = {2002},
author = {El Badia, Abdellatif and Ha-Duong, Tuong},
}

@article{Leone2018,
  author={G. Leone and M. A. Maisto and R. Pierri
      },
  journal={IEEE Trans. Antennas Propag.}, 
  title={Application of Inverse Source Reconstruction to Conformal Antennas Synthesis}, 
  year={2018},
  volume={66},
  number={3},
  pages={1436--1445}}

@article{Dassios2005,
title = { On the non-uniqueness of the inverse {MEG} problem},
journal = {Inverse Problems},
volume = {21},
pages = {L1--L5},
year = {2005},
author = {G. Dassios and A. Fokas and F. Kariotou},
}

@article{Wang2018,
title = {Solving the multi-frequency electromagnetic inverse source problem by the {F}ourier method},
journal = {J. Differ. Equ.},
volume = {265},
pages = {417--443},
year = {2018},
author = {
 G. Wang and F. Ma and  Y. Guo and J. Li},
}

@article{Valdivia2012,
title = {Electromagnetic source identification using multiple frequency information},
journal = {Inverse Problems},
volume = {28},
pages = {115002},
year = {2012},
author = {
N. P. Valdivia},
}

@article{Wang2019F,
title = {{F}ourier method for identifying electromagnetic sources with multi-frequency far-field data},
journal = {J. Comput. Appl. Math.},
volume = {358},
number={},
pages = {279--292},
year = {2019},
author = {
X. Wang and M. Song and Y. Guo and H. Li and H. Liu}
}

@article{ChengIsakovLu2016,
  author  = {Cheng, Jin and Isakov, Victor and Lu, Shuai},
  title   = {Increasing stability in the inverse source problem with many frequencies},
  journal = {J. Differ. Equ.},
  year    = {2016},
  volume  = {260},
  number  = {5},
  pages   = {4786--4804}
}

@article{Isakov2021,
title = { Uniqueness and increasing stability in electromagnetic inverse source problems},
journal = {J. Differ. Equ.},
volume = {283},
pages = {110--135},
year = {2021},
author = {V. Isakov and J.-N. Wang},
}

@book{Kupradze1979,
  author    = {Kupradze, V. D. and Gegelia, T. G. and
               Basheleishvili, M. O. and Burchuladze, T. V.},
  title     = {Three-Dimensional Problems of the Mathematical Theory
               of Elasticity and Thermoelasticity},
  series    = {North-Holland Ser. Appl. Math. Mech.},
  volume    = {25},
  publisher = {North-Holland},
  address   = {Amsterdam},
  year      = {1979}
}

@article{CMAMP404311,
 author  = {Chang, Yan and Guo, Yukun and Klibanov, M. V. and Li, Jingzhi},
  title   = {A direct sampling method to reconstruct the source of elastic waves from far-field pattern},
  journal = {Comput. Math. Math. Phys.},
  volume  = {66},
  number  = {1},
  year    = {2026},
  pages   = {136--147},
}

@article{bleistein1977nonuniqueness,
  author  = {Bleistein, N. and Cohen, J. K.},
  title   = {Nonuniqueness in the inverse source problem in acoustics and electromagnetics},
  journal = {J. Math. Phys.},
  volume  = {18},
  year    = {1977},
  pages   = {194--201}
}

@incollection{nguyen2023reconstructing,
  author    = {Nguyen, Loc H. and Vu, Huong T. T.},
  title     = {Reconstructing a space-dependent source term via the quasi-reversibility method},
  booktitle = {Advances in Inverse Problems for Partial Differential Equations},
  series    = {Contemp. Math.},
  volume    = {784},
  pages     = {103--118},
  publisher = {AMS},
  year      = {2023},
  doi       = {10.1090/conm/784/15755}
}

@article{acosta2012multifrequency,
  author  = {Acosta, S. and Chow, S. and Taylor, J. and Villamizar, V.},
  title   = {On the multi-frequency inverse source problem in heterogeneous media},
  journal = {Inverse Problems},
  volume  = {28},
  year    = {2012},
  pages   = {075013}
}

@article{Nguyen_2024,
doi = {10.1088/1361-6420/ad9e2a},
url = {https://doi.org/10.1088/1361-6420/ad9e2a},
year = {2025},
publisher = {IOP Publishing},
volume = {41},
number = {1},
pages = {015003},
author = {Harris, Isaac and Le, Thu and Nguyen, Dinh-Liem},
title = {A direct reconstruction method for radiating sources in {M}axwell’s equations with single-frequency data},
journal = {Inverse Problems} 
}

@article{Nguyen_2023,
title = {On reconstruction of small sources from {C}auchy data at a fixed frequency},
journal = {Appl. Math. Lett.},
volume = {145},
pages = {108765},
year = {2023},
issn = {0893-9659},
doi = {https://doi.org/10.1016/j.aml.2023.108765},
url = {https://www.sciencedirect.com/science/article/pii/S0893965923001970},
author = {Isaac Harris and Thu Le and Dinh-Liem Nguyen} 
}

@article{WANG2022,
title = {Direct imaging for the moment tensor point sources of elastic waves},
journal = {J. Comput. Phys.},
volume = {448},
pages = {110731},
year = {2022},
issn = {0021-9991},
doi = {https://doi.org/10.1016/j.jcp.2021.110731},
url = {https://www.sciencedirect.com/science/article/pii/S0021999121006264},
author = {Xianchao Wang and Yukun Guo and Sara Bousba},
}

@article{BAO202012,
title = {Stability for the inverse source problems in elastic and electromagnetic waves},
journal = {J. Math. Pures Appl.},
volume = {134},
pages = {122--178},
year = {2020},
issn = {0021-7824},
doi = {https://doi.org/10.1016/j.matpur.2019.06.006},
url = {https://www.sciencedirect.com/science/article/pii/S0021782419301229},
author = {Gang Bao and Peijun Li and Yue Zhao},}

@article{Hauer2005,
title = { On uniqueness and non-uniqueness for current reconstruction from magnetic fields},
journal = {Inverse Problems},
volume = {21},
pages = {955--967},
year = {2005},
author = {K.-H. Hauer and L. K{\"u}hn and R. Potthast},
}

@article{Bao2010,
title = {A multi-frequency inverse source problem},
journal = {J. Differ. Equ.},
volume = {249},
pages = {3443--3465},
year = {2010},
author = {G. Bao and J. Lin and F. Triki},
}

@article{Wang2019,
  author = {Song, Minghui and Wang, Xianchao},
  title = {A {F}ourier method to recover elastic sources with multi-frequency data},
  journal = {East Asian Journal on Applied Mathematics},
  year = {2019},
  volume = {9},
  number = {2},
  pages = {369--385},
  doi = {10.4208/eajam.250518.041118},
  url = {https://doi.org/10.4208/eajam.250518.041118}
}

@article{Isakov_2007,
doi = {10.1088/0266-5611/23/4/019},
url = {https://doi.org/10.1088/0266-5611/23/4/019},
year = {2007},
month = {jul},
publisher = {},
volume = {23},
number = {4},
pages = {1689},
author = {Subbarayappa, Deepak Aralumallige and Isakov, Victor},
title = {On increased stability in the continuation of the {Helmholtz} equation},
journal = {Inverse Problems},}

@article{Valdivia_2009,
doi = {10.1088/0266-5611/25/11/115005},
url = {https://doi.org/10.1088/0266-5611/25/11/115005},
year = {2009},
month = {oct},
publisher = {},
volume = {25},
number = {11},
pages = {115005},
author = {Eller, Matthias and Valdivia, Nicolas P},
title = {Acoustic source identification using multiple frequency information},
journal = {Inverse Problems},}

@article{Monk2006,
title = {The inverse source problem for {M}axwell’s equations},
journal = {Inverse Problems},
volume = {22},
pages = {1023--1035},
year = {2006},
author = {R. Albanese and P. Monk},
}

@article{Peijun2017,
  author  = {Li, Peijun and Yuan, Ganghua},
  title   = {Increasing stability for the inverse source scattering problem with multi-frequencies},
  journal = {Inverse Probl. Imaging},
  volume  = {11},
  number  = {4},
  pages   = {745--759},
  year    = {2017},
  issn    = {1930-8337},
  doi     = {10.3934/ipi.2017035}
}

@article{Bao2017,
author = {Bao, Gang and Chen, Chuchu and Li, Peijun},
title = {Inverse Random Source Scattering for Elastic Waves},
journal = {SIAM J. Numer. Anal.},
volume = {55},
number = {6},
pages = {2616--2643},
year = {2017},
doi = {10.1137/16M1088922}
}

@article{Inui2005,
title = { An identification method of dipolar sources in homogeneous space for time-harmonic {M}axwell’s equations},
journal = {Sci. Math. Jpn.},
volume = {62},
pages = {119--129},
year = {2005},
author = {H. Inui  and K. Ohnaka},
}

@article{Abdelaziz2017,
title = {Some remarks on the small electromagnetic inhomogeneities reconstruction problem },
journal = {Inverse Probl. Imaging},
number={},
volume = {11},
pages = {1027--1046},
year = {2017},
author = {Abdelaziz, Batoul and El Badia, Abdellatif and El Hajj, Ahmad},
}

@article{zhang2019,
  author = {Zhang, Deyue and Guo, Yukun and Li, Jingzhi and Liu, Hongyu},
  title = {Locating Multiple Multipolar Acoustic Sources Using the Direct Sampling Method},
  journal = {Commun. Comput. Phys.},
  year = {2019},
  volume = {25},
  number = {5},
  pages = {1328--1356},
  doi = {10.4208/cicp.OA-2018-0020},
  url = {https://doi.org/10.4208/cicp.OA-2018-0020}
}

@article{Loc2019,
    author = {Nguyen, Loc H. and Q. Li and Klibanov, M. V. },
    title = {A convergent numerical method for a multi-frequency inverse source problem in
inhomogeneous media},
    journal = {Inverse Probl. Imaging},
volume = {13},
pages = {1067--1094},
    year = {2019}
}
}

\end{document}